\documentclass[11pt,reqno]{amsart}
\usepackage[T1]{fontenc}
\usepackage{lmodern,mathtools,amssymb,mathrsfs,booktabs}
\ifdefined\pdfglyphtounicode
  \InputIfFileExists{glyphtounicode-cmr.tex}{}{}
\fi
\usepackage[hmargin=1.10in,vmargin=1.08in,headheight=15pt]{geometry}
\usepackage[dvipsnames]{xcolor}
\definecolor{ink}{HTML}{174965}
\usepackage[colorlinks=true,linkcolor=ink,citecolor=ink,urlcolor=ink]{hyperref}
\hypersetup{
  pdftitle={Central nonvanishing of Dirichlet twists and stabilization in cyclotomic towers},
  pdfauthor={Vicen\c{t}iu Pa\c{s}ol and George C. \c{T}urca\c{s}},
  pdfdisplaydoctitle=true
}
\usepackage{enumitem}
\setlist{leftmargin=2em}
\newtheorem{thm}{Theorem}
\newtheorem{lemma}[thm]{Lemma}
\newtheorem{cor}[thm]{Corollary}
\newtheorem{prop}[thm]{Proposition}
\newcommand{\Q}{\mathbf Q}
\newcommand{\Z}{\mathbf Z}
\newcommand{\C}{\mathbf C}
\newcommand{\F}{\mathbf F}
\newcommand{\ind}{\mathbf 1}
\newcommand{\Gal}{\operatorname{Gal}}
\newcommand{\ord}{\operatorname{ord}}
\newcommand{\rk}{\operatorname{rank}}
\newcommand{\an}{\mathrm{an}}
\title[Dirichlet twists and cyclotomic towers]{Central nonvanishing of Dirichlet twists\\
and stabilization in cyclotomic towers}

\author{Vicen\c{t}iu Pa\c{s}ol}
\address[V.~Pa\c{s}ol]{Simion Stoilow Institute of Mathematics of the Romanian Academy, Bucharest, Romania}

\author{George C. \c{T}urca\c{s}}
\address[G.~C.~\c{T}urca\c{s}]{Babe\c{s}-Bolyai University, Cluj-Napoca, Romania}

\date{}

\begin{document}

\begin{abstract}
Let $g$ be a holomorphic cuspidal newform of even weight and
arbitrary nebentypus. For all sufficiently large primes $p$ and
every primitive Dirichlet character $\xi$ of conductor $p^n$
with $n\ge4$, the twist of $g$ by $\xi$ has nonzero central
value. Consequently, if $A$ is an
abelian quotient of $J_1(N)$ over $\Q$ and $F/\Q$ is finite
abelian, the points of $A$ over $F(\mu_{p^\infty})$ are
already defined over $F(\mu_{p^3})$ for all sufficiently large
$p$. In the cyclotomic $\Z_p$-extension this is stabilization
at the layer of degree $p^2$ over $F$.  Explicit bounds also give
nonvanishing at smaller prime powers and at composite conductors.
\end{abstract}
\maketitle

\section{Introduction}

Let $g$ be a normalized holomorphic cuspidal newform of weight
$2m\ge2$, level $N$ and arbitrary nebentypus. For a primitive
Dirichlet character $\xi$ of conductor $q$, let $L(g,\xi,z)$
be the $L$-function of the coefficientwise twist. Its centre
is $m$.

\begin{thm}\label{th:fixed}
There is a bound $p_0(g)$ such that
\[
                         L(g,\xi,m)\ne0
\]
for every prime $p>p_0(g)$, every $n\ge4$ and every primitive
character $\xi$ of conductor $p^n$.
\end{thm}

Rohrlich's theorem gives only finitely many exceptional twists
when the conductor primes belong to a fixed finite set
\cite[Theorem 13.5(2), p.~227]{Ka}. Chinta~\cite{Ch} studied
analytic ranks of elliptic curves in cyclotomic fields.
Here the prime can vary: the cutoff is independent of the
conductor exponent, and the same bound $n\ge4$ applies in
every even weight. No lower bound is imposed on the order of
the character on the roots of unity of order dividing $p-1$.

For a complementary nonvanishing result in degree one, see
\cite{DIPP}. There, first and second twisted moment asymptotics
give a positive proportion of nonvanishing central values for
Hecke characters of fixed order as the conductor varies. Here
the newform is fixed, the character order is allowed to vary,
and the conclusion holds for every primitive character in
the prime-power range of Theorem~\ref{th:fixed}.

There is a related question of Greenberg about minimal analytic
rank when the newform varies and the set of ramified primes is
fixed \cite[\S4.2.1]{PPV}. Here the newform is fixed, only its
Dirichlet twists are considered, and the ramifying prime varies.

Stabilization of rational points is a central question in
Mazur's study of abelian varieties in towers~\cite[\S1(a), p.~184]{Maz}.
Let $A$ be an abelian quotient of $J_1(N)$ over $\Q$ and $F/\Q$
a fixed finite abelian extension. Write $F_j=F(\mu_{p^j})$ and
$F_\infty=\bigcup_{j\ge1}F_j$.

\begin{thm}\label{th:groups}
For all sufficiently large $p$ in terms of $A,F$ and every field
$\Q\subseteq L\subseteq F_\infty$,
\[
                         A(L)=A(L\cap F_3).
\]
If $[L:\Q]<\infty$, the analytic ranks over the two fields agree.
\end{thm}

In the cyclotomic $\Z_p$-extension of $F$ this is stabilization
at the layer of degree $p^2$ over $F$. It applies to every
elliptic curve over $\Q$, with or without complex multiplication,
and in arbitrary rank. In contrast with finite generation for
fixed ramification \cite[Theorem 14.4, pp.~235--237]{Ka}, the
statement specifies a layer uniformly as $p$ varies. It concerns
the group of points itself, not just its rank.
Theorem~\ref{th:groups} is deduced from Theorem~\ref{th:fixed} in
\S\ref{sec:rank}.

Let $L/\Q$ be a finite abelian extension and
$\nu$ a character of $\Gal(L/\Q)$. Under the nonvanishing
hypotheses of \S\ref{sec:descent}, Kato's
theorem~\cite[Corollary 14.3(2), p.~235]{Ka} gives finiteness of
$A(L)[I_\nu]$, where $I_\nu$ is the kernel of $\nu$ on the
integral group ring. Hence the $\nu$-eigenspace in
$A(L)\otimes\C$ vanishes. The torsion of $A$ over the maximal
abelian extension of $\Q$ is
finite by Ribet~\cite[Theorem 1, p.~315]{Rib}.

We average a mollified central value over a set of conjugates
of $\xi$ under automorphisms fixing the Hecke field of $g$.
Central vanishing is simultaneous on these conjugates
(\S\ref{sec:average}, see also \cite[pp.~14 and 16]{Ch}).
In the proof of Theorem~\ref{th:fixed}, let $U$ be the
Teichm\"uller subgroup modulo $q=p^n$ and put
$s=\ord(\xi|_U)$ and $d=\ord\xi=sp^{n-1}$. For large $p$ we
average over the conjugates $\xi^a$ with
$a\in(\Z/d\Z)^\times$ and $a\equiv1\bmod s$. These characters
agree with $\xi$ on $U$. The dual part of the approximate
functional equation then involves sums of normalized Kloosterman
sums over $U$. For $n\ge2$ their
mean fourth power is at most a constant times the additive
energy of $U$, the number of quadruples in $U$ with equal
pairwise sums (Lemma~\ref{lem:four}). For this choice of $U$
and $n\ge2$, Theorem~\ref{th:energy} asks for
$Nm^2|U|E_{p^n}(U)\le q^{1-\delta}$. The diagonal gives
$E_{p^n}(U)\ge(p-1)^2$, ruling this out for $n=2,3$.
Prime conductor has a separate local estimate. For fixed $g$
the trivial bound $O(p^3)$ suffices for $n\ge5$, and any fixed
power saving over it modulo $p^2$ suffices for $n=4$.
At smaller exponents one must take account of the order of
the character on $U$.

The results at small exponents and at conductors with several
prime factors are stated in \S\ref{sec:quantitative-twists}.
In weight two the prime-power results also supply the nonzero
finite-layer modular-symbol sums or differences used in~\cite[Theorem 4]{Orb}. That paper studies
Greenberg's cyclotomic $\mu$-vanishing problem. Nonvanishing over
$\C$ does not suffice: the vanishing of $\mu$ requires nonvanishing
modulo a prime of the coefficient field.

\section{Bounds at small exponents and at composite conductors}
\label{sec:quantitative-twists}

\subsection{Prime powers}
For $q=p^n$ with $p$ odd, write $s$ for the order of $\xi$ on
the Teichm\"uller subgroup. Primitivity gives $\ord\xi=s p^{n-1}$.
A large $s$ permits a smaller subgroup in the fourth moment.

\begin{thm}\label{th:tame}
Fix $\eta>0$. For $p$ sufficiently large in terms of $g,\eta$,
one has $L(g,\xi,m)\ne0$ in each of the following ranges.
\[
 \begin{array}{lccc}
 q &p&p^2&p^3\\ \midrule
 \text{lower bound on }s
    &p^{7/10+\eta}&p^{3/7+\eta}&p^{1/7+\eta}
 \end{array}
\]
\end{thm}

At prime conductor Dasgupta and Khan~\cite[Theorem 1.2]{DK}
obtain the exponent $45/52+\eta$ for a newform with rational
coefficients and trivial nebentypus. Shekhar, Singh and Singh
\cite[Theorem 1.2]{SSS} obtain $7/10+\eta$ for elliptic curves.
At conductors $p^2$ and $p^3$ the exponents come from an elementary
bound for the additive energy of groups of Teichm\"uller units
(Corollary~\ref{cor:third}). A sharp incidence bound in prime
fields~\cite{Lewko} lowers them to $55/131$ and $101/776$
(Theorem~\ref{th:tame-sharp}). Neither version gives nonvanishing
at $s=1$. No result outside the appendix uses the incidence bound.

 Keep $A,F$ as in Theorem~\ref{th:groups}.

\begin{thm}\label{th:ranks}
For every $\epsilon>0$,
\[
 \begin{array}{lccc}
 L&F_1&F_2&F_\infty\\ \midrule
 \rk A(L)\ll_{A,F,\epsilon}
     &p^{7/10+\epsilon}&p^{10/7+\epsilon}&p^{15/7+\epsilon}
 \end{array}
\]
The same bounds hold for analytic ranks over number fields
contained in $F_1$, $F_2$ and $F_\infty$, respectively.
\end{thm}

\subsection{Several primes}
Let $q\ge3$, let $d$ be the order of $\xi$ and write
$\operatorname{rad}(q)$ for the product of the distinct primes
dividing $q$. Their number may grow with $q$.

\begin{thm}\label{th:conductor}
Fix $\eta>0$. For $q$ sufficiently large in terms of $g,\eta$,
one has $L(g,\xi,m)\ne0$ if
\[
          d\ge q^{3/4+\eta}
          \qquad\text{or}\qquad
          q\ge\operatorname{rad}(q)^{7/2+\eta}.
\]
\end{thm}

Primes common to $q$ and $N$ are allowed. In particular the
conclusion holds for all sufficiently large $q$ in which each
prime occurs to exponent at least four. The exponent $7/2$ is
lowered to $66/19$ in Theorem~\ref{th:conductor-sharp}.

Suppose each prime divisor of $q$ occurs to exponent at least two.
Put $D=\operatorname{rad}(q)$. Let $\mathcal T_q$ be the product
of the Teichm\"uller subgroups at the odd prime powers and of
$\{\pm1\}$ at the dyadic factor, if present. Write $s$ for the
order of $\xi$ on $\mathcal T_q$, the least common multiple of
its local tame orders.

\begin{thm}\label{th:prod}
For each $\delta>0$ there is a $\kappa>0$ depending only on
$\delta$ such that
\begin{equation}\label{eq:pure}
                q\ge D^{3+\delta},\qquad (s,q/D)\le q^\kappa
\end{equation}
imply $L(g,\xi,m)\ne0$ for all sufficiently large $q$ in terms
of $g,\delta$.
\end{thm}

For a character of the compositum of the cyclotomic
$\Z_p$-extensions of $\Q$, one has $s=1$. The nontrivial local
factors have conductor exponent at least two at odd primes and at
least three at $2$. For these characters the order condition
in \eqref{eq:pure} is automatic. A prime cube does not meet the
remaining inequality $q\ge D^{3+\delta}$.

At a composite conductor the Galois conjugates $\xi^a$ use the same exponent $a$ at every prime. For example, if $\xi$ is the product of quartic characters of conductors $5$ and $13$, no Galois automorphism inverts one local character without inverting the other: both have values in $\mathbf Q(i)$. Thus the global orbit need not be the product of the local orbits. This dependence can also involve principal units: the order on the principal units at one prime may share a factor with the tame order at another. The joint fourth moment
of \S\ref{sec:mix} gives the exponent $7/2$. To reach $66/19$
the appendix uses a saving in additive energy when the image in
the principal units is large, and an interval second moment when
it is small (Proposition~\ref{pr:choice}).
The weaker dependence in \eqref{eq:pure} permits a direct
interval estimate (\S\ref{sec:prod}).

For squarefree $D$ with sufficiently large prime factors, the
corresponding rank bounds over $F$ are
$O_{A,F,\epsilon}(D^{7/2+\epsilon})$ in the full compositum
$F(\mu_{D^\infty})$ and $O_{A,F,\epsilon}(D^{2+\epsilon})$
in the compositum of the cyclotomic $\Z_p$-extensions for
$p\mid D$. Theorem~\ref{th:several} specifies a finite layer
in each tower. Theorem~\ref{th:move} allows the base field to vary.

The criterion from which these results are derived is
Theorem~\ref{th:energy}. It is stated in \S\ref{sec:average},
which also treats the direct part of the approximate functional
equation; \S\ref{sec:dual} treats the dual part and proves
Theorem~\ref{th:fixed}. The energy bound for
Theorem~\ref{th:tame} is Corollary~\ref{cor:third} in
\S\ref{sec:polynomial}; it also suffices for
Theorem~\ref{th:fixed}.
The fourth-moment estimate of \S\ref{sec:mix} serves the
composite conductors. In \S\ref{sec:conclude} the condition
$(q,N)=1$ is removed and Theorem~\ref{th:conductor} is proved;
\S\ref{sec:prod} contains the proof of Theorem~\ref{th:prod}.
The applications to points and ranks are in \S\ref{sec:rank}.
The appendix contains the sharper exponents.

\section{A nonvanishing criterion}\label{sec:average}

We reduce central nonvanishing to a bound involving the character
kernel and its local additive energies.
Averaging a mollified central value over the Galois conjugates of the twist reduces nonvanishing to a bound involving the character kernel and its local additive energies.

Let $K$ be the Hecke field of $g$. The coefficientwise twist
and its associated newform agree away from finitely many primes
\cite[\S2.3, pp.~4--5]{LW}. On either side all reciprocal roots
at $\ell$ have modulus at most $\ell^{m-1/2}$
\cite[(14.10.5), p.~241]{Ka}. At $\ell\mid q$ the
coefficientwise factor is $1$. Thus the two orders of vanishing
at $m$ agree even if the primitive level drops.

Assume for now that $(q,N)=1$, and let $d$ be the order of $\xi$.
Choose $c\mid d$ such that
$K\cap\Q(\mu_d)\subseteq\Q(\mu_c)$. In the unit group
$G=(\Z/q\Z)^\times$ the characters in the average below agree
on the subgroup
\(U=\ker \xi^c\). Thus \(R=|U|=c\varphi(q)/d .
\)
The subgroup $U$ need not be a product of local subgroups.
Filter it by the primes dividing $q$, taken in decreasing order.
For $p^n\parallel q$ let $U_{\le p}$ consist of the elements
of $U$ with component $1$ at every larger prime. Let $A_p$ be
its image in $(\Z/p^n\Z)^\times$ and $r_p=|A_p|$. The kernel
$U_{<p}$ of this projection has order prime to $p$, since every
remaining prime is smaller than $p$. In particular $R=\prod_{p\mid q}r_p$.

For a set $D$ of residues modulo $P$, its additive energy $E_P(D)$
is the number of ordered quadruples in $D^4$ with
$d_1+d_2\equiv d_3+d_4\pmod P$.
For $P=p^n\parallel q$ write $D_p$ for the units $v\bmod P$
with $v^2\in A_p$. Put
\[
 \mathscr E=\prod_{p\mid q}\mathscr E_p,\qquad
 \mathscr E_p=
 \begin{cases}
 E_{p^n}(D_p)&p\text{ odd},\ n\ge2,\\
 \min\{r_p^3,r_p^2+p^{-1/2}r_p^4\}&p\text{ odd},\ n=1,\\
 r_p^3&p=2 .
 \end{cases}
\]

\begin{thm}\label{th:energy}
Fix $0<\delta<1$. Allow $g$ and $\xi$ to vary with $(q,N)=1$.
For any $c$ as above, the condition
\begin{equation}\label{eq:criterion}
                  Nm^2 R \mathscr E\le q^{1-\delta}
\end{equation}
implies $L(g,\xi,m)\ne0$ for $q\ge q_0(\delta)$, independently
of the other data.
\end{thm}

The factor $\mathscr E$ controls the fourth moment over $G$ of
the sums of Kloosterman sums over $U$ which arise in the dual
part of the approximate functional equation
(Lemma~\ref{lem:four}).

In the proof, $q^{o(1)}$ denotes a factor bounded by
$C_{\delta,\epsilon}q^\epsilon$ for every $\epsilon>0$, uniformly
in the level, weight, Hecke field and factorization of $q$.
Auxiliary product lengths depend only on $\delta,\epsilon$.
In \S\ref{sec:polynomial} and
\S\S\ref{sec:couples}--\ref{sec:localize} the asymptotic
parameter is $p$. Put \(e(x)=\exp(2\pi i x)\) and \(e_q(x)=e(x/q)\). The Gauss sum of \(\xi\) is
\[
\tau(\xi)=\sum_{x\bmod q}\xi(x)e_q(x).
\]  Characters
are extended by zero on nonunits. A bar denotes complex conjugation.

\subsection{The Galois average}
Write $\mathcal A$ for the uniform average over
\begin{equation}\label{eq:orbit}
 \xi^a,\qquad a\in(\Z/d\Z)^\times,\qquad a\equiv1\bmod c.
\end{equation}
These characters are primitive of the same parity as $\xi$.
The automorphisms in \eqref{eq:orbit} fix $K\cap\Q(\mu_d)$,
so extend to $K(\mu_d)$ over $K$.

To check that vanishing passes to this orbit, put for $r\in\Q$
\[
 I_g(r)=\int_0^\infty g(r+iy)y^{m-1}\,dy .
\]
Cuspidality gives convergence at both ends. Each combination
$I_g(r)\pm I_g(-r)$ lies in $K$ after division by its own
fixed nonzero period, by rationality of the signed eigensymbols
on $\Gamma_1(N)$ \cite[Definition 4.7 and Theorem 4.8, pp.~427--428]{GS}.
On the path from $r$ to $\infty$ take the functional on
$(zX+Y)^{2m-2}$ which gives $(z-r)^{m-1}$, absorbing the fixed
factor $2\pi i^{m+1}$ into the periods. Under $z\mapsto-\bar z$
this functional goes to the one at $-r$ with sign $(-1)^{m-1}$.
The Mellin integral gives
\begin{equation}\label{eq:mellin}
 \sum_{x\bmod q}\bar\xi(x)I_g(x/q)
 =\tau(\bar\xi)\frac{\Gamma(m)}{(2\pi)^m} L(g,\xi,m).
\end{equation}
This follows by expansion in the half-plane of absolute
convergence and continuation to $m$ \cite[Theorem 4.14, p.~429]{GS}.
Pair $x$ with $-x$ on the left. After division by the selected
period the sum lies in $K(\mu_d)$, and an automorphism over $K$
acts only on the character values. The Gauss sums are nonzero.

Use $\psi$ as the variable in the average and put
$w(v)=\mathcal A(\psi(v))$. Then
\begin{equation}\label{eq:mass}
 w(uv)=\xi(u)w(v)\quad(u\in U),\qquad
 \sum_{v\in G}|w(v)|\le R q^{o(1)} .
\end{equation}
The first identity follows from $c\mid a-1$. Write
$\xi(v)=e_d(j(v))$. Without the condition $(a,d)=1$ the average
would be $\xi\,\ind_U$. There are $\varphi(d)/\varphi(c)$ choices
of $a$. In M\"obius inversion on $(a,d)$, the condition $k\mid a$
for $k\mid d$ requires $(k,c)=1$. Together with $a\equiv1\bmod c$
it gives a progression of step $ck$ and length $d/(ck)$. Hence
\begin{equation}\label{eq:mob}
 |w(v)|\le\frac{d}{\varphi(d)}
 \sum_{\substack{k\mid d\\(k,c)=1}}\frac1k\,
                 \ind_{d/(ck)\mid j(v)} .
\end{equation}
The progression sum vanishes unless $d/(ck)\mid j(v)$, and
its normalized absolute value is at most $d/(k\varphi(d))$.
The indicated subgroup has order $Rk$, since the image of
$\xi$ is cyclic of order $d$. Summing gives \eqref{eq:mass}.

\subsection{Splitting the Mellin integral}
Write $g(z)=\sum_{j\ge1}a_j e(jz)$, put $b_j=a_j/j^m$ and
let $b_j^\#$ be the Dirichlet inverse of $b_j$. The reciprocal
root bound above, applied to the Euler product and its inverse,
gives uniformly in the level and weight
\begin{equation}\label{eq:divisor}
 |b_j|,\ |b_j^\#|\le d_2(j)/\sqrt j ,
\end{equation}
where $d_2$ is the divisor function. Put
\[
 V_m(t)=\frac{\Gamma(m,mt)}{\Gamma(m)}\quad(t>0),\qquad
 XY=\frac{Nm^2q^2}{4\pi^2}.
\]
Then $0\le V_m\le1$, $1-V_m(t)\ll t$, and
$V_m(t)\ll e^{-t/4}$, absolutely. Indeed
$1-V_m(t)\le (mt)^m/m!\le(et)^m$, which suffices for $t\le1/e$.
For $t\ge4$ bound the tail by $2^m e^{-mt/2}$.

Let $g^c(z)=\overline{g(-\bar z)}$, let $\varepsilon$ be the
nebentypus and put
$W_N=\left(\begin{smallmatrix}0&-1\\N&0\end{smallmatrix}\right)$.
Dividing the operator in~\cite[Proposition 4.4, p.~13]{Zy} by
$N^m$ gives the determinant-normalized formula
\[
                 g|_{2m}W_N=w_g g^c,\qquad |w_g|=1.
\]
Splitting \eqref{eq:mellin} at $y=m/(2\pi X)$ gives
\begin{align}
 L(g,\xi,m)
 &=\sum_{j\ge1}b_j\xi(j)V_m(j/X)\notag\\
 &\quad +(-1)^m w_g\varepsilon(q)\xi(N)\frac{\tau(\xi)^2}{q}
   \sum_{j\ge1}\overline{b_j\xi(j)}\,V_m(j/Y).
 \label{eq:split}
\end{align}
To check the scalar, choose $A,C$ with $Aq-NCx=1$ and put
$\sigma=\left(\begin{smallmatrix}A&x\\NC&q\end{smallmatrix}\right)$.
The matrix $W_N\sigma^{-1}$ sends $x/q+iy$ to
$C/q+i/(Nq^2 y)$. Since $g^c|W_N=w_g^{-1}g$, this gives
\[
 g(x/q+iy)=\frac{(-1)^m w_g\varepsilon(q)}{(Nq^2y^2)^m}
 g^c\left(\frac Cq+\frac{i}{Nq^2y}\right).
\]
On the lower interval $1/(Nq^2y)$ runs from infinity to
$m/(2\pi Y)$.
Since $C\equiv-(Nx)^{-1}\bmod q$, the weight $\bar\xi(x)$
becomes $\xi(-N)\xi(C)$. The Gauss sum on this side contributes
$\tau(\xi)/\tau(\bar\xi)$, so $\tau(\xi)\tau(\bar\xi)=\xi(-1)q$
gives precisely the factor in \eqref{eq:split}.

Take the mollifier length $M$ and the two summation lengths to be
\begin{equation}\label{eq:lengths}
 M=q^{\delta/16},\qquad X=q^{2-\delta/2}/R^2,\qquad
 Y=\frac{Nm^2}{4\pi^2}R^2q^{\delta/2}.
\end{equation}
The diagonal in $A_p^4$ gives $\mathscr E_p\ge r_p^2$ in the
energy case, and the same bound holds in the other cases.
Thus $Nm^2R^3\le Nm^2R\mathscr E\le q^{1-\delta}$ and
\begin{equation}\label{eq:budget}
 R\le q^\beta,\quad \beta=(1-\delta)/3,\qquad
 X\ge q^{4/3+\delta/6},\qquad RY/q\ll q^{-\delta/2}.
\end{equation}
Replace $\xi$ in \eqref{eq:split} by $\psi$,
multiply by $\sum_{h\le M} b_h^\#\psi(h)$ and take $\mathcal A$.
The direct sum requires only \eqref{eq:budget}.
The upper bound for the fourth moment enters in the dual sum.

\subsection{Short products}
For $l=hj\le M$ replace $V_m(j/X)$ by 1. By \eqref{eq:divisor}
the total error is $\ll q^{o(1)}M^{3/2}/X$ and Dirichlet inversion
leaves exactly 1. For $l>M$ the coefficient before averaging is
bounded by
\[
 C_\epsilon l^{-1/2+\epsilon}\exp(-l/(4MX)).
\]
For $l>q$ sum along each residue class. Comparison with an integral
gives $\ll q^{o(1)}\sqrt{MX}/q$ per class. By \eqref{eq:mass} the
total cost is $\ll q^{o(1)}R\sqrt{MX}/q=q^{-7\delta/32+o(1)}$.

For $M<l\le q$ use short products as in~\cite[Lemma 2.1]{SSS}.
For $1\le T\le q$ and each fixed integer $r\ge1$, one has
\begin{equation}\label{eq:short}
 \sum_{l\le T}|w(l)|\le q^{o(1)}
       R^{1/r}(1+T^r/q)^{1/r}.
\end{equation}
Products of $r$ integers at most $T$ in the subgroup of order
$Rk$ in \eqref{eq:mob} take at most $Rk(1+T^r/q)$ values.
Each has $q^{o(1)}$ factorizations by the divisor bound. Take
$r$th roots and sum with the weights in \eqref{eq:mob}.

On a dyadic interval ending at $T>M$, the weight is
$\ll q^{o(1)}T^{-1/2}$. For $T>q^{2/3}$ the mass bound gives
$O(q^{-\delta/3+o(1)})$ by \eqref{eq:budget}. Otherwise choose
$r$ least with $T^r\ge q^{2/3}$. Then $r\le1+16/\delta$ and
$q^{2/3}\le T^r\le q^{4/3}$. By \eqref{eq:short} the $r$th
power of the weighted bound, apart from $q^{o(1)}$, is at most
\[
 R\left((T^r)^{-1/2}+(T^r)^{1/2}/q\right)\ll q^{-\delta/3}.
\]
Thus the direct sum is $1+o(1)$.

\section{The dual sum}\label{sec:dual}
We bound the dual sum by combining a fourth moment of the Kloosterman
sums with a count of ratios in short intervals. This proves the
nonvanishing criterion of \S\ref{sec:average}.

For a unit $b$ modulo $P$ put
\[
 S(b;P)=\sum_{x\in(\Z/P\Z)^\times} e_P(x+bx^{-1}),\qquad
 \operatorname{Kl}_P(b)=P^{-1/2}S(b;P).
\]
Division in $e_P$ and in $\operatorname{Kl}_P$ means
multiplication by the inverse modulo $P$. Put
\[
       \mathcal K(t)=\sum_{u\in U}\xi(u)\operatorname{Kl}_q(tu),
       \qquad \mathcal K(tu)=\bar\xi(u)\mathcal K(t)\quad(u\in U).
\]
Opening both Gauss sums at a unit $z$ gives
\begin{equation}\label{eq:dualav}
 \mathcal A\left(\psi(z)\frac{\tau(\psi)^2}{q}\right)
 =\frac1q\sum_{u\in G} w(u)S(u/z;q)
 =q^{-1/2}\sum_{v\in G/U} w(v)\mathcal K(v/z).
\end{equation}
Fix $u=zxy$ in the two Gauss variables and sum over $x$.
By \eqref{eq:mass} the last summands are independent of
representatives and $\sum_{v\in G/U}|w(v)|\le q^{o(1)}$.

At prime modulus the second bound in the definition of
$\mathscr E_p$ rests on a correlation of Kloosterman sums.
For $a_1,\ldots,a_4\in\F_p^\times$ put
$m_b=\#\{i:a_i=b\}$. If any $m_b$ is odd, then
\begin{equation}\label{eq:klsource}
  \sum_{x\in\F_p^\times}\prod_{i=1}^4\operatorname{Kl}_p(a_i x)
                        \ll\sqrt p.
\end{equation}
Indeed the four dilations $x\mapsto a_i x$ have common domain
$\F_p^\times$. In~\cite[Proposition 3.2 and (3.6), p.~15]{FGKM}
the main term is $p$ times the product of Sato--Tate moments
of orders $m_b$. One order is one, so this product vanishes.
See also~\cite[Lemma 4.1 and (4.5)]{DK}.

\begin{lemma}\label{lem:four}
With $\omega(q)$ denoting the number of distinct prime divisors,
there is an absolute constant $C$ such that
\[
 \sum_{t\in(\Z/q\Z)^\times}|\mathcal K(t)|^4
 \le C^{\omega(q)}q\mathscr E
, \qquad |\mathcal K(t)|\le C^{\omega(q)}R.
\]
\end{lemma}

\begin{proof}
For odd $p$ and $P=p^n$ with $n\ge2$, the local formula is
\begin{equation}\label{eq:roots}
 \operatorname{Kl}_{P}(b)=
 \sum_{v^2=b\bmod P} e_P(2v)
 \begin{cases}
 1 & (n\text{ even}),\\
 \epsilon_p\bigl(\frac vp\bigr) & (n\text{ odd}),
 \end{cases}
\end{equation}
where $\epsilon_p=p^{-1/2}\sum_{a\bmod p}e_p(a^2)$ has modulus one.
For $n=2k$ the sum over lifts of $x\bmod p^k$ vanishes unless
$x^2=b\bmod p^k$. Each surviving class contains a unique root
$v$ modulo $P$, and the phase is constant there. For $n=2k+1$
sum first over lifts of $x\bmod p^{k+1}$. The same condition
modulo $p^k$ leaves the classes $x=v+p^k a$, $a\bmod p$.
Since $3k\ge2k+1$,
\[
 x+b/x\equiv 2v+p^{2k}v^{-1}a^2\pmod P .
\]
The quadratic Gauss sum gives \eqref{eq:roots}. At $p=2$,
summing over the lifts of a class modulo $2^{\lceil n/2\rceil}$
still forces $x^2=b\bmod 2^{\lfloor n/2\rfloor}$. There are at
most four roots modulo the latter power, giving
$|\operatorname{Kl}_P|\le4\sqrt2$. For prime modulus, Weil's
bound gives $|\operatorname{Kl}_p|\le2$ \cite[(1.23)]{FGKM}.
The pointwise estimate follows by the Chinese remainder theorem,
since for $(P,Q)=1$
\[
 \operatorname{Kl}_{PQ}(t)=
    \operatorname{Kl}_P(t/Q^2)\operatorname{Kl}_Q(t/P^2).
\]

Since the kernel $U$ need not be a product, separate the largest
remaining prime $p$. Write $P=p^n$ and let $Q$ be the product of
the other remaining prime powers. Absorb the fixed rescalings into unit
variables $x,w$ modulo $P,Q$. A choice of lift to $U_{\le p}$
for each $a\in A_p$ gives the sum
\[
              \sum_{a\in A_p}\operatorname{Kl}_{P}(xa)\,k_a(w).
\]
Each $k_a$ is a multiplicative translate of the weighted sum on
$U_{<p}$ times the value of $\xi$ on the lift. Thus $B=\sum_{w\in(\Z/Q\Z)^\times}|k_a(w)|^4$ is independent
of $a$, with $B=1$ for $Q=1$. It suffices by induction to bound the fourth moment
over $x,w$ by $CP\mathscr E_p B$.

Suppose $p$ is odd and $n\ge2$, and write $D=D_p$ and $t=|D|$. Squaring on the group of units has
kernel of order two and image of index two, so $r_p\le t\le2r_p$.
The sum vanishes unless $xA_p$ contains a square. Each contributing
$x$ has exactly $t$ representations $x=v^2/a_0$ with $v$ a unit
and $a_0\in A_p$, since the roots form one coset $vD$.
By \eqref{eq:roots}, at fixed $a_0$ the sum has absolute value
\[
 \left|\sum_{h\in D}
      \Big(\frac hp\Big)^n e_P(2vh)\,k_{a_0h^2}(w)\right|.
\]
Extend the sum of fourth powers to all $v\bmod P$. Since $2$
is a unit, orthogonality gives a factor $P$ and imposes
$h_1+h_2=h_3+h_4\bmod P$. For each quadruple H\"older bounds
$\sum_{w\in(\Z/Q\Z)^\times}\prod_{i=1}^{4}|k_{a_0h_i^2}(w)|$ by $B$. Sum over $a_0$
and divide by the multiplicity $t$ to get $(r_p/t)PE_P(D)B$.

For $P=p$ odd, expand in the real Kloosterman sums. On the
$O(r_p^2)$ quadruples with all multiplicities even, the sum
over $x$ is $O(p)$ by Weil's bound. On the others apply
\eqref{eq:klsource}. H\"older in $w$ gives
$\ll p(r_p^2+p^{-1/2}r_p^4)B$.

For $P=p$ or $P=2^n$, Cauchy's inequality and the pointwise
bound give $\ll r_p\sum_a|k_a(w)|^2$ for the square at fixed
$x,w$. The sum of squares over $x$ is at most
$P\sum_a|k_a(w)|^2$ by multiplicative Parseval. Indeed the
transform of $\operatorname{Kl}_P$ is a Gauss sum squared divided
by $\sqrt P$, of modulus at most $\sqrt P$ even for imprimitive
characters. Thus the sum of fourth powers is
\[
 \ll P r_p\sum_{a,b\in A_p}
       \sum_{w\in(\Z/Q\Z)^\times}|k_a(w)k_b(w)|^2
 \le P r_p^3 B.
\]
up to an absolute constant. This gives both bounds at odd
primes of exponent one and completes the induction.
\end{proof}

\subsection{Ratios in a short interval}

On an interval, the invariance of $|\mathcal K|$ under $U$
leads to a count of pairs with ratio in $U$. The weighted
version enters in \S\ref{sec:prod}. For the product method see
\cite[Theorem 1 and (8)--(9)]{CG} and~\cite[Lemmas 2.3--2.4]{SSS}.

\begin{lemma}\label{lem:fractions}
Let $A\ge2$ and let $U$ be a subgroup of $(\Z/A\Z)^\times$ of
order $R$ with $R^3\le A$. For a unit coset $C$ of $U$ let $m_C$
count the positive integers at most $J$ in $C$. Then for $J\ge1$
\begin{equation}\label{eq:var}
 \sum_C (m_C-JR/A)^2\ll A^{o(1)}J,\qquad
 \sum_C m_C^2\ll A^{o(1)}(J+RJ^2/A).
\end{equation}
If $(A,B)=1$ and $w$ is a nonnegative $B$-periodic function
of mean at most $H$, then
\begin{equation}\label{eq:period}
 \sum_{\substack{1\le j,j'\le J\\(jj',A)=1,\ j/j'\in U}}w(j)
 \ll (AB)^{o(1)} JH
       \left(\sqrt B+\frac{JR}A+\frac{BR}J+\frac{BR}{\sqrt A}\right).
\end{equation}
\end{lemma}

\begin{proof}
Let $(a_u,b_u)$ be a shortest nonzero vector, of sup norm
$\lambda_u$, in the lattice
\[
           \Lambda_u=\{(a,b)\in\Z^2:a\equiv ub\bmod A\},
           \qquad u\in U .
\]
Its determinant is $A$ and $\lambda_u\ll\sqrt A$ by pigeonholing.
A vector with first coordinate one has length less than $A$
for a suitable second coordinate. Thus $a_u b_u\ne0$. The key
estimate is
\begin{equation}\label{eq:slopes}
               \sum_{u\in U}\frac{(a_u,B)}{\lambda_u}
                                      \ll(AB)^{o(1)}\sqrt B .
\end{equation}

For $s\mid B$ count $u$ with $\lambda_u\le T\ll\sqrt A$ and
$s\mid a_u$. Write $d=(a_u,A)=(b_u,A)$. Then $(a_u,b_u)=d$.
Indeed a common factor of $a_u/d,b_u/d$ is prime to $A/d$.
Cancelling it modulo $A/d$ and multiplying by $d$ would shorten
the vector if the factor exceeded one.

The image $U'$ modulo $A/d$ has order $R'$ with $L=R/R'\le d$.
Since $(s,A)=1$, the reduced fraction
\[
                 \frac{a_u/(ds)}{b_u/d}
\]
has both coordinates prime to $A/d$. It belongs to $s^{-1}U'$
there and determines $u$ up to $L$ choices. Fix $d$ and the
signs. Count reduced positive fractions in one coset with
numerator at most $T/(ds)$ and denominator at most $T/d$.
Put $Y=T/(d\sqrt s)$.

Their number $N$ satisfies, for each fixed integer $k\ge1$,
\begin{equation}\label{eq:rectangle}
           N^k\ll_k A^{o(1)}R'\left(1+Y^{2k}d/A\right).
\end{equation}
Colour the primes through $T$ independently red or blue with
equal probability. Retain fractions with red numerator primes
and blue denominator primes. Coprimality gives survival probability
at least $2^{-\omega(|a_u b_u|)}\ge A^{-o(1)}$, so some colouring
retains $N A^{-o(1)}$ fractions. Products of $k$ of these have
no cancellation and hence $A^{o(1)}$ representations.

In a fixed unit residue modulo $m$ there are
$O(1+X_1X_2/m)$ reduced positive fractions with component bounds
$X_1,X_2$. Scale by $X_2/X_1$. Two scaled fractions in $[0,1]$
differ by at least $m/(X_1X_2)$ since their unscaled determinant
is a nonzero multiple of $m$. Above one take reciprocals. The
products lie in one coset of $U'$ with $m=A/d$ and $X_1X_2=Y^{2k}$.
This proves \eqref{eq:rectangle}.

To include the lifts, recall that $LY\le dY=T/\sqrt s$.
For $Y\le A^\epsilon$ count all pairs, at cost
$LY^2\le A^\epsilon T/\sqrt s$. For $Y\ge R'$ use
$R=LR'\le T/\sqrt s$. Otherwise take $k$
least with $Y^k\ge R'$, so $k\le1+1/\epsilon$ and $Y^k<(R')^2$.
Since
\[
          R'Y^k d/A\le (R')^3d/A\le d/L^3\le d/L ,
\]
\eqref{eq:rectangle} gives $LN\ll A^{o(1)}LY(1+d/L)^{1/k}
\ll A^{o(1)}T/\sqrt s$. First fix $\epsilon$ arbitrarily small
and then the divisor losses for the bounded $k$. Summing over
$d\mid A$ gives $A^{o(1)}T/\sqrt s$ as claimed.
Dyadic summation in $T$, followed by summation over $s\mid B$
with weight $s$, proves \eqref{eq:slopes}.

For \eqref{eq:var} take $B=1$. Summing $m_C^2$ counts points in
$\Lambda_u\cap(0,J]^2$ with unit first coordinate, summed over $u$.
In inclusion-exclusion, divisibility of that coordinate by $l\mid A$
gives a lattice of determinant $Al$ and minimum $\lambda\ge\lambda_u$.
By the planar case of \cite[Theorem~5.4]{Widmer}, its count in $(0,J]^2$ is
\[
  \frac{J^2}{Al}+O(1+J/\lambda_u).
\]
For $J\ge\lambda_u$ the error is $O(J/\lambda_u)$. For $J<\lambda_u$ the box contains no lattice point and $J^2/(Al)\ll J/\lambda_u$, since $\lambda_u\ll\sqrt A$. Thus the error is $O(J/\lambda_u)$ in either case. Consequently
\[
 \sum_C m_C^2=\frac{R J^2\varphi(A)}{A^2}+O(A^{o(1)}J)
\]
by \eqref{eq:slopes}. With $\sum_C m_C=J\varphi(A)/A+O(d_2(A))$
this gives both claims in \eqref{eq:var}.

For \eqref{eq:period} positivity permits dropping the unit
condition on each lattice. Suppose $\lambda_u\le J$.
Complete the shortest vector to a lattice basis and reduce
the parallel component of the second vector modulo the first.
The resulting vector $(a',b')$ has length $O(A/\lambda_u)$.
Each first coordinate in the square then has the form
\[
       a_u x+a'y,\qquad |x|\ll J/\lambda_u,\qquad
                             |y|\ll J\lambda_u/A
\]
by the determinant formula. Put $s=(a_u,B)$. Since the first
coordinate of the lattice runs over all integers, $(a_u,a')=1$.
Thus every block of $B/s$ consecutive $x$ and $s$ consecutive
$y$ gives a complete residue system modulo $B$. Each block
costs at most $BH$. Covering the rectangle costs
\[
 \ll BH\left(1+\frac{Js}{B\lambda_u}\right)
        \left(1+\frac{J\lambda_u}{As}\right).
\]
Sum using \eqref{eq:slopes} and $\lambda_u\ll\sqrt A$ to
obtain \eqref{eq:period}.
\end{proof}

To pass from interval bounds to the dual sum, note that after
Gauss averaging the dual terms carry a factor $q^{-1/2}$,
absolute coset weights of total $q^{o(1)}$ for each mollifier index,
and weights $O_\epsilon(j^{-1/2+\epsilon}V_m(j/Y))$. Suppose
the kernels in these terms satisfy, uniformly in the required
unit scalings $b$,
\begin{equation}\label{eq:dual-interval}
 \frac1{\sqrt{qJ}}\sum_{\substack{1\le j\le J\\(j,q)=1}}|\mathcal K(bj)|
        \ll q^{o(1)} C J^a \qquad(1\le J\le Yq^{\delta/4}),
        \qquad 0\le a\le1/4 .
\end{equation}
This bounds the dual sum by $q^{o(1)}\sqrt M C Y^a$ plus an
error smaller than any fixed power of $q^{-1}$. Indeed each
dyadic interval costs $q^{o(1)}C J^a\exp(-J/(8Y))$ before
the mollifier sum; for $a=0$ the additional logarithm is
harmless. A final truncated interval satisfies the same bound.
Above $Yq^{\delta/4}$ the polynomial pointwise bound and the
exponential weight give the stated error. This argument also
applies at modulus $Q$ after a bounded cusp expansion.

\begin{proof}[Conclusion of the proof of Theorem~\ref{th:energy}]
For $J\le Yq^{\delta/4}$, \eqref{eq:budget} gives $R^3\le q$
and $RJ\ll q$. Hence the counts in Lemma~\ref{lem:fractions}
satisfy $\sum_Cm_C^2\ll q^{o(1)}J$. By coset invariance of
$|\mathcal K|$, H\"older and Lemma~\ref{lem:four}, for every
unit $a$,
\begin{align*}
 \sum_{\substack{1\le j\le J\\(j,q)=1}}|\mathcal K(aj)|
 &\le \Big(\sum_C m_C\Big)^{1/2}
      \Big(\sum_C m_C^2\Big)^{1/4}
      \left(\frac1R\sum_{t\in(\Z/q\Z)^\times}
                 |\mathcal K(t)|^4\right)^{1/4}\\
 &\ll q^{o(1)}J^{3/4}(q\mathscr E/R)^{1/4}.
\end{align*}
In \eqref{eq:dualav} take $z=Nh/j$. The interval estimate has
$C=(\mathscr E/(qR))^{1/4}$ and $a=1/4$ in
\eqref{eq:dual-interval}. Thus the dual contribution is
\[
 \ll q^{o(1)}\sqrt M\left(\frac{Y\mathscr E}{qR}\right)^{1/4}
       +O(q^{-2})\ll q^{-3\delta/32+o(1)}
\]
by \eqref{eq:lengths} and the hypothesis.

To check uniformity put $r_0=1+\lceil16/\delta\rceil$ and
$\kappa_0=\delta/(8r_0)$. Before the $q^{o(1)}$ losses, all
errors together are
\[
 \ll M^{3/2}/X+q^{-7\delta/32}+q^{-\delta/(4r_0)}+q^{-3\delta/32}
 \ll q^{-2\kappa_0}.
\]
In Lemma~\ref{lem:fractions} take the initial spacing loss below
$\kappa_0/4$. The product lengths there and in \eqref{eq:short}
are now bounded in terms of $\delta$. All divisor functions have
bounded order and arguments at most a fixed power of $q$.
Together with $d/\varphi(d)$, the dyadic logarithms and
$C^{\omega(q)}$ these cost $O_\delta(q^{3\kappa_0/4})$ on
choosing the divisor exponents sufficiently small. The Mellin
weight is uniform in $m$, and no bound on a period or a field
degree enters. Thus
\[
 \mathcal A\left(L(g,\psi,m)\sum_{h\le M} b_h^\#\psi(h)\right)
             =1+O_\delta(q^{-\kappa_0}).
\]
This excludes simultaneous vanishing on \eqref{eq:orbit}.
\end{proof}

\subsection{Prime powers of exponent at least four}
\begin{proof}[Proof of Theorem~\ref{th:fixed}]
Let $q=p^n$, $n\ge4$. For large $p$ one has $p\nmid 2N$ and
$K$ is unramified at $p$. In $\Q(\mu_d)$, $d=sp^{n-1}$, the
fixed field of inertia at $p$ is $\Q(\mu_s)$. Thus
$K\cap\Q(\mu_d)\subseteq\Q(\mu_s)$, and one may take $c=s$
in Theorem~\ref{th:energy}. Since $\xi^s$ is faithful on the
principal units, $U$ is the Teichm\"uller subgroup. The quotient
by $U$ has odd order, so $D_p=U$.

Reduction modulo $p^2$ identifies $U$ with the Heilbronn subgroup
$\mathcal T_{p^2}=\{x^p\bmod p^2:p\nmid x\}$ and preserves
additive relations.
Hence
\[
 Nm^2R\mathscr E\le Nm^2(p-1)E_{p^2}(\mathcal T_{p^2}).
\]
One has $E_{p^2}(\mathcal T_{p^2})\ll p^{32/13}(\log p)^{14/13}$
by \cite[Theorem~24]{SSV}. In fact any bound $\ll p^{3-\eta}$
with fixed $0<\eta<1$ suffices, for instance that of
Corollary~\ref{cor:third}: $q^{1-\eta/8}\ge p^{4-\eta/2}$
absorbs $O_g(p^{4-\eta})$ uniformly in $n$. Theorem~\ref{th:energy}
now applies.
\end{proof}

For $n=3$ and $s=1$ the diagonal alone gives
$R\mathscr E\ge(p-1)^3$ for $c=1$. Increasing $c$ can only
enlarge both factors. Thus no improvement of the energy bound
alone gives \eqref{eq:criterion} in this case.

\section{Sums in two cosets}\label{sec:polynomial}

This section bounds the additive energy of a group
of Teichm\"uller units modulo $p^2$ in terms of its order. The
bound rests on a count of the solutions of $a+b=1$ in two cosets
of the group. Sharper bounds are given in the appendix.

Let $p$ be odd, let $\pi:\Z/p^2\Z\to\F_p$ be reduction, and let
$D$ be a multiplicative subgroup of units on which $\pi$ is
injective. Thus $D$ is a subgroup, possibly the whole, of the
Heilbronn subgroup $\mathcal T_{p^2}$ of all Teichm\"uller
representatives modulo $p^2$ \cite[(2), p.~58, and \S3, p.~60]{VSS}.
Put $t=|D|$ and $h=(p-1)/t$. For two unit cosets of
$D$ write
\[
             n(A,B)=\#\{(a,b)\in A\times B:a+b=1\}.
\]
The constants in this section and in
\S\S\ref{sec:couples}--\ref{sec:localize} are absolute unless a
dependence is indicated.

\subsection{The graph of the truncated logarithm}
The elements of $D$ are the Teichm\"uller lifts $z^p\bmod p^2$
of the elements $z\in\pi D$. This power is independent of the
integer lift of $z$. To describe the carry in addition, put
\[
 f(X)=\sum_{j=1}^{p-1}\frac{X^j}j\in\F_p[X],
 \qquad
 \mathcal C(x)=(x^t,(1-x)^t)\quad(x\in\F_p\setminus\{0,1\}).
\]
 For an integer lift $\widetilde x$ of $x$,
\begin{equation}\label{eq:carry}
  \widetilde x^p+(1-\widetilde x)^p\equiv1-pf(x)\pmod{p^2}.
\end{equation}
Indeed $\binom pj\equiv(-1)^{j-1}p/j\pmod{p^2}$ for $0<j<p$.
Write a unit uniquely as $(1+pc)x^p$, with $c\in\F_p$ and
$x\in\F_p^\times$. The pair $(c,x^t)$ specifies its coset.
By \eqref{eq:carry}, the equation $a+b=1$ becomes
\[
      a=(1+pc)x^p,\qquad b=(1+pd)(1-x)^p,\qquad
      f(x)=cx+d(1-x).
\]
Thus $n(A,B)$ counts the $x$ in the fibre of $\mathcal C$
specified by the reductions of $A$ and $B$ for which
$(x,f(x))$ lies on the line $y=cx+d(1-x)$.
The fibre and the line determine $A$ and $B$
\cite[pp.~88--90]{Mal}.

Write $N_i=|F_i|$ for the sizes of the fibres $F_i$ of $\mathcal C$.
Then
\begin{equation}\label{eq:cells}
             \sum_iN_i\le p,\qquad \sum_i N_i(N_i-1)\le t^2 .
\end{equation}
Indeed, for distinct $x,y$ in the same fibre, $x/y$ and
$(1-x)/(1-y)$ are distinct elements of $\pi D$. The two ratios
determine $x,y$.

\subsection{An auxiliary polynomial}
Heath-Brown used $f$ for the full group of Teichm\"uller units
\cite[Lemmas~1--4 of the author's version]{HB}. Malykhin~\cite[p.~87, remark after
Lemma 1]{Mal} used one of the two power conditions together with
$f$ and suggested that the other would give a bound $(tl)^{2/3}$
for $l$ prescribed triples. He observed that the powers alone
give this for $l<p^3/t^4$. Grouping the powers of $1-X$
with those of $f$ reduces independence within each block to
interpolation with multiplicities.

\begin{lemma}\label{lem:block}
If $A,B,D_0$ are positive integers with $ABD_0\le t$ and $D_0\le h$,
the $ABD_0$ residues
\[
 X^a(1-X)^{dt} f(X)^b\pmod{X^t},\qquad
 0\le a<A,\quad 0\le b<B,\quad 0\le d<D_0,
\]
are linearly independent over $\F_p$.
\end{lemma}

\begin{proof}
For each $b,d$ change basis from $X^a$ to $(1-X)^a$. Substitute
$X=1-\exp(-Z)$ modulo $Z^t$. The linear term is $Z$, so this
gives an isomorphism of truncated rings. The identity
$f(X)=-\log(1-X)\bmod X^t$ gives $f(1-\exp(-Z))=Z\bmod Z^t$,
since the denominators below degree $t$ are prime to $p$.
The new columns are $Z^b\exp(\lambda Z)$ at the $AD_0$ nodes
$\lambda=-(dt+a)$, distinct modulo $p$ by $A\le t$ and
$tD_0\le p-1$.

In the first $ABD_0$ coefficient rows multiply row $j$ by $j!$,
starting at $j=0$. Its entries are the $b$th derivatives of
$Z^j$ at $\lambda$. A polynomial in the kernel of the transpose
has degree less than $ABD_0$ and multiplicity at least $B$ at
each node, since $B<p$. Hence it vanishes.
\end{proof}

\begin{lemma}\label{lem:poly}
Let $(F_i,\ell_i)$, $1\le i\le l$, be pairs consisting of a
fibre $F_i$ of $\mathcal C$ and a nonvertical line $\ell_i$.
The same fibre may occur in several pairs. The number of
distinct $x$ such that $x\in F_i$ and $(x,f(x))\in\ell_i$
for some $i$ is $O((tl)^{2/3})$ in each of the following cases.
\begin{enumerate}[label=\textup{(\roman*)}]
\item The lines are horizontal and $l\le t$.
\item The lines are arbitrary and $l\le\min(t^2,h\sqrt p)$.
\end{enumerate}
\end{lemma}

\begin{proof}
Put $R_0=(t^2/l)^{1/3}$ and $W=(tl)^{1/3}$, so $R_0 W=t$.
If $R_0<2000$, the prescribed fibres contain at most
$t^2+l\le 2R_0^2 W^2$ points by \eqref{eq:cells}. Hence suppose
$R_0\ge2000$. Choose
\[
 A=\lfloor R_0/10\rfloor,\quad C=\lceil W\rceil,\quad
 D_0=\min(h,C),\quad B=\lceil W/D_0\rceil,\quad J=\lfloor R_0/1000\rfloor .
\]
Consider
\[
 P(X)=\sum_{a,b,c,d} z_{abcd}\,
 X^{a+ct}(1-X)^{dt} f(X)^b
\]
where the four indices start at zero and are respectively less
than $A,B,C,D_0$. Since $W\le BD_0\le W+D_0\le 3W$,
\[
 ABD_0\le t,\qquad ABCD_0\ge R_0W^2/40 .
\]
The degree is $O(tW)$, since $B>1$ implies
$D_0=h$ and $(B-1)p\le Wp/h\le 2tW$.

By Lemma~\ref{lem:block}, $P$ is nonzero whenever the coefficients
are not all zero. Indeed, divide by $X^{ct}$ for the least $c$
with a nonzero block, then reduce modulo $X^t$.

Let $\mathscr L=X(1-X)d/dX$, so that $\mathscr L f=X-X^p$.
After $j$ applications to a monomial of $P$, factor out
$X^{ct}(1-X)^{dt}$. The remaining polynomial in $X,X^p,f$ has
total degree at most $a+j$ in the first two variables and degree
at most $b$ in the third. Indeed $\mathscr L$ kills $X^p$ and
the logarithmic derivative of the factor is $ct(1-X)-dtX$.
At the prescribed points replace $X^p$ by $X$ and the powers
$X^t,(1-X)^t$ in the factor by their constant values on \(F_i\).

In (i) substitute the prescribed constant for $f$. In (ii) the
affine substitution increases the degree by at most $B-1$. Here
\[
 \frac{W}{hR_0}=\frac{l^{2/3}}{ht^{1/3}}
 \le \left(\frac{p}{ht}\right)^{1/3}\le2,\qquad B\le 1+2R_0 .
\]
For a fixed $j$ this leaves degree at most $A-1+j$ in (i),
at most $A-1+j+B-1$ in (ii). Setting these polynomials identically
zero for $0\le j<J$ at each prescription imposes at most
\[
    lJ(A+J+2R_0+1)<R_0W^2/40\le ABCD_0
\]
homogeneous linear conditions, since $lR_0^2=R_0W^2$.
Choose a nonzero solution. In $\mathscr L^j$ the coefficient of
the $j$th derivative is $(X(1-X))^j$, nonzero at each counted
$x$. Thus all ordinary derivatives below order $J$ vanish there.
As $J<p$, every such root has multiplicity at least $J$, giving
$O(tW/R_0)=O((tl)^{2/3})$ distinct roots.
\end{proof}

Case (ii) is used only in the appendix (\S\ref{sec:couples}).

\subsection{An elementary bound for differences}
For $z\bmod p^2$ put $r(z)=\#\{(a,b)\in D^2:a-b=z\}$, and write
$E=\sum r^2=E_{p^2}(D)$ and $E_3=\sum r^3$.

\begin{cor}\label{cor:third}
For representatives $z_i$ of $l$ distinct unit cosets one has
$\sum_i r(z_i)\ll(tl)^{2/3}$. Consequently
\begin{equation}\label{eq:diff}
 \#\{z\ne0:r(z)\ge \Delta\}\ll t^3/\Delta^3\quad(\Delta\ge1),\qquad
 E_3\ll t^3\log(2t),\qquad E\ll t^{5/2}.
\end{equation}
\end{cor}

\begin{proof}
Every nonzero difference is a unit by injectivity of $\pi$
on $D$. Since $r$ is constant on unit cosets and $r(0)=t$, its
sum over a set of representatives is $(t^2-t)/t=t-1$.
This suffices for $l>t$. Suppose $l\le t$.

For $a-b=z_i$ the pair $(a/z_i,-b/z_i)$ has sum $1$. The cosets
$z_i^{-1}D,-z_i^{-1}D$ have the same coordinate $c$ in the pair
$(c,x^t)$, since $-1$ is a
Teichm\"uller unit. Thus \eqref{eq:carry} prescribes the horizontal line $y=c$ above the corresponding fibre of $\mathcal C$. Even as $i$ varies, the abscissa
$x=\pi(a/z_i)$ determines the solution. Indeed $\pi(a/b)=x/(x-1)$
determines $a/b\in D$, hence the coset $(a/b-1)D$ of the
difference. This fixes $i$, and the ratio and the difference
then determine $a,b$. Lemma~\ref{lem:poly}(i) now bounds the
number of distinct abscissae, hence the sum of the $r(z_i)$.

For $l$ cosets of multiplicity at least $\Delta$, the estimate
$l\Delta\ll(tl)^{2/3}$ gives $l\ll t^2/\Delta^3$. Each coset has $t$
elements. On $\Delta\le r(z)<2\Delta$, $z\ne0$, the sum of cubes is thus
$O(t^3)$. Sum over dyadic $\Delta\le t$ and include $r(0)=t$. For
squares, use $\sqrt t\sum r=t^{5/2}$ up to $\sqrt t$ and sum
$O(t^3/\Delta)$ on dyadic blocks above it.
\end{proof}

For a proof of Theorem~\ref{th:fixed} independent of \cite{SSV},
take $D=\mathcal T_{p^2}$ and use only the case $l=1$ above. It gives
\[
 E\le t^2+(t^2-t)\max_{z\ne0}r(z)\ll t^{8/3}.
\]
Thus $Nm^2R\mathscr E\ll_g p^{11/3}$, whereas
$q^{15/16}\ge p^{15/4}$ for $n\ge4$.

\subsection{The three small exponents}

\begin{proof}[Proof of Theorem~\ref{th:tame}]
Let $C$ be a conductor of $K\cap\Q^{\rm ab}$. For $p\nmid 2NC$
the intersection of $\Q(\mu_C)$ with $\Q(\mu_d)$ is
$\Q(\mu_{(C,s)})$, since $d=sp^{n-1}$. In
Theorem~\ref{th:energy} take $c=(C,s)$. Then
\[
                        R=c(p-1)/s\ll_g p/s.
\]
At $n=1$ the hypothesis gives $R\ll_g p^{3/10-\eta}$.
Thus $R\mathscr E\le R^3+p^{-1/2}R^5$ is smaller than $p$
by a fixed power.

At $n=2,3$ the group $D_p$ consists of Teichm\"uller units.
Its order $t$ satisfies $R\le t\le2R$, and reduction gives
$E_q(D_p)\le E_{p^2}(D_p\bmod p^2)$. By Corollary~\ref{cor:third}
this is $O(t^{5/2})$, so that $R\mathscr E\ll t^{7/2}$. The
hypothesis gives $t\ll_g p^{4/7-\eta}$ at $n=2$ and
$t\ll_g p^{6/7-\eta}$ at $n=3$. In both cases $t^{7/2}$ is
smaller than $p^n$ by a fixed power, which absorbs the fixed
factor $Nm^2$ in \eqref{eq:criterion}.
\end{proof}

\section{A fourth-moment estimate for composite conductors}\label{sec:mix}

We prove a fourth-moment estimate for the dual sum at composite
conductors. The estimate retains the dependence between local factors
and is used in \S\ref{sec:conclude} to prove nonvanishing.

At a prime dividing the conductor just once, Lemma~\ref{lem:four}
can cost $p^3$ in the fourth moment. In isolation, multiplicative
Fourier inversion costs only $p^2$. But a value at one prime
can determine a principal unit at another. Group the square
roots by their residues at the repeated primes. After multiplicative Fourier inversion at the odd primes dividing \(q\) exactly once, different groups of square roots can contribute to the same coset of characters. The fourth-moment estimate counts these coincidences.

Write $G_a=(\Z/a\Z)^\times$ and $q=BQ$, where $B$ is the product
of the odd primes dividing $q$ exactly once. Write $t$ for the
product of the odd primes dividing $Q$. In $G_q$ let $W$ consist
of elements trivial modulo $B$, congruent to $1$ modulo $t$, and
congruent to $1$ modulo $(4,Q)$. Empty products have value one,
and $\operatorname{Kl}_1=1$. Let $\rho\ge1/2$ be a fixed exponent
such that, for every odd prime $p$, every group of units modulo
$p^2$ on which reduction modulo $p$ is injective has additive
energy $O(p^{3-\rho}\log(2p)^C)$ with absolute constants.
Corollary~\ref{cor:third} allows $\rho=1/2$.
Theorem~\ref{th:localenergy}, in the appendix, allows $\rho=5/9$.
For $a\ge1$ put
\[
 T_*(q,a)=\prod_{\substack{p^n\parallel q,\ p\ \mathrm{odd},\ n\ge2\\
                             p^{n-1}\le2aB}}p .
\]

\begin{thm}\label{th:mix}
Let $U\subset G_q$ be a subgroup, let $\beta$ be a character of $U$,
and put $a=|U\cap W|$. Then
\begin{equation}\label{eq:mix}
 \frac1q\sum_{x\in G_q}
  \left|\sum_{u\in U}\beta(u)\operatorname{Kl}_q(xu)\right|^4
 \ll q^{o(1)}a^3 B^{5/2} t^{3-\rho}
           \min\{t,2aB,T_*(q,a)\}^{\rho-1/2}.
\end{equation}
The estimate is uniform in $U,\beta$. For $\rho=1/2$ the bound
is $q^{o(1)}a^3(Bt)^{5/2}$.
\end{thm}

The proof follows Lemma~\ref{lem:labels}. The intervening
lemmas supply the estimates for the multiplicative Fourier
expansion and for the additive energy of the square-root labels.

\subsection{Two multiplicative differences}

Let $H$ be a subgroup of a group $G$, and let $F$ be a
complex-valued function on a left coset $gH$. For $v\in H$
define the multiplicative difference by
\[
  \Delta_v F(x)=F(xv)\overline{F(x)},\qquad x\in gH.
\]
If $F(x)=e(\phi(x))$ with $\phi$ real-valued, then
$\Delta_v F(x)=e(\phi(xv)-\phi(x))$.
In the Fourier transform divide by the group order and conjugate
the character. On principal units the phase below has Fourier
coefficients of constant modulus on their support. Two differences
with suitable shifts remove the dependence on frequency.
For the general method of $p$-adic stationary phase, compare
\cite[Lemma~7, p.~591]{BM}. We give the calculation here to
record the second-difference identity used in
Lemma~\ref{lem:collect}.

\begin{lemma}\label{lem:phase}
Let $P=1+p^l\Z/p^n\Z$, where $1\le l\le n$, and require $l\ge3$
if $p=2$. Let $0\le j\le n$ and $p\nmid c$. For
$f(x)=e_{p^j}(c(x-1))$ the Fourier support is a coset of
a subgroup $\Omega$ of $\widehat P$ of order $H=p^{\max(0,j-2l)}$.
On it $A=\sqrt H\,\widehat f$ has modulus one. There is a
subgroup $T'\le\Omega$ with
\[
 |C|\le |C\cap T'|^2\qquad (C\le\Omega)
\]
such that $\Delta_\epsilon\Delta_\delta A$ is constant for all
$\delta,\epsilon\in T'$. Both groups depend only on $p,n,l,j$.
The characters in the support agree with $f$ on $\Omega^\perp$.
\end{lemma}

\begin{proof}
For $j\le2l$ the phase is a character and both groups are trivial.
Otherwise put $P_i=1+p^i\Z/p^n\Z$. The average of $\Delta_h f(x)$
over $x=1+p^l u$ equals $f(h)$ on $P_{j-l}$ and zero elsewhere.
Its Fourier coefficients in $h$ are $|\widehat f|^2$. Thus
the support consists of all extensions of $f|_{P_{j-l}}$, each
squared modulus is $1/H$ and $\Omega=P_{j-l}^\perp$.

Put $J=\lceil j/2\rceil$, $r=\lfloor j/2\rfloor$ and
$T'=P_J^\perp$. Its order in the cyclic group $\Omega$ is
$p^{\lceil(j-2l)/2\rceil}$, giving the asserted inequality.
Fix $\nu$ in the support. In $\widehat f(\nu)$ average first
over translates by $z\in P_J$. Only $x$ satisfying
\[
                 \nu(z)=e_{p^j}(cx(z-1))\qquad(z\in P_J)
\]
can contribute. They form one class $x_0\bmod p^r$, unchanged
on replacing $\nu$ by any member of $\nu T'$.

For even $j$, the character $\delta\in T'$ is constant on this
class. For odd $j$, choose $d\bmod p$ with
$\bar\delta(1+p^r b)=e_p(cdb)$ and put $s=1+p^r d$.
This is possible since $\delta$ is trivial on $P_{r+1}$ and $r\ge1$.
For $x=x_0(1+p^r b)$,
\[
 f(xs)/f(x)=e_{p^j}(cx_0(s-1))e_p(cdb)
\]
since $x_0\equiv1\bmod p$. Changing variables by $s$ gives
\[
 \frac{A(\nu\delta)}{A(\nu)}
  =\bar\delta(x_0)e_{p^j}(-cx_0(s-1))\nu(s).
\]
The choice of $s$ depends only on $\delta$. Replacing $\nu$ by
$\nu\epsilon$ leaves $x_0$ unchanged and multiplies the ratio by
$\epsilon(s)$. For even $j$ the ratio is $\bar\delta(x_0)$,
unchanged under this replacement.
\end{proof}

The lemma holds for products of such phases at distinct primes.
Every subgroup of the product of the $\Omega$ splits into
local components by coprimality of their orders.

\subsection{A fourth moment over character cosets}

Write $G=G_B$, $X=\widehat G$ and $X_r=\widehat G_r$ for $r\mid B$.
With $\tau_B$ defined using $e_B$, put
\[
 K(\chi)=\frac{\tau_B(\chi)^2}{B}
       =\frac1{\sqrt B}\sum_{x\in G}\chi(x)\operatorname{Kl}_B(x).
\]
The sum defining $K(\chi)$ uses $\chi$ rather than $\bar\chi$,
so Fourier inversion below uses the inverse argument. Write $\mathbb E$ for the average
over the indicated finite set.

\begin{lemma}\label{lem:hyp}
For a prime $\ell\mid B$ put $K_\ell=\tau_\ell^2/\ell$ on
$X_\ell$. For $v,w\in X_\ell$ both nontrivial, possibly equal
or inverse, and every $u\in\F_\ell^\times$,
\begin{equation}\label{eq:hyp}
 \left|\sum_{\eta\in X_\ell}\eta(u)
                   \Delta_w\Delta_v K_\ell(\eta)\right|
                       \le4\sqrt\ell .
\end{equation}
\end{lemma}

\begin{proof}
Opening the eight Gauss sums gives $(\ell-1)/\ell^4$
times
\[
 \sum_{\substack{x_i,y_i\in\F_\ell^\times\ (1\le i\le4)\\
                          u\prod x_i=\prod y_i}}
 (vw)(x_3x_4)\bar v(y_1y_2)\bar w(y_3y_4)
      e_\ell\left(\sum x_i-\sum y_i\right).
\]
The sum in the display is the hypergeometric sum of Katz
\cite[\S2, pp.~3--4]{Katz} at $u^{-1}$. Its lists
$(1,1,vw,vw)$ and $(v,v,w,w)$ are disjoint since $v,w\ne1$.
Its negative is the trace of the rank-four middle extension,
lisse and pure of weight seven off $1$. The trace formula holds
also at $1$. The stalk there is the space of inertia invariants,
of dimension at most four, with Frobenius weights at most seven
by~\cite[Lemma 1.8.1, p.~175]{WeilII}. The factor
$(\ell-1)/\ell^4$ gives \eqref{eq:hyp}.
\end{proof}
The use of complete local correlations is akin to the
trace-function estimates of Fouvry, Kowalski and Michel
\cite{FKM-products}. The averaging here differs from that in
Dunn and Radziwi\l\l's work on Patterson's conjecture
\cite{DR-Patterson}: the modulus $B$ is fixed, and the character
shifts may have arbitrary order. A bound for the complete
local correlations does not by itself give the fourth moment
over a collection of character cosets. One must also account
for repeated cosets and for the primes at which one of the
shifts is trivial.
\begin{lemma}\label{lem:collect}
Let $\Gamma\le X$ and let $\pi:\Gamma\to\Omega_0$ be a
surjection with kernel of order $b$. For $T_0\le\Omega_0$ assume
$|C|\le|C\cap T_0|^2$ for every $C\le\Omega_0$, and put
$R_0=\pi^{-1}(T_0)$. For a finite index set $I$, take cosets
$\chi_i\Gamma$, $i\in I$, with multiplicities $n_s$ for
$s\in X/\Gamma$. On the $i$th coset let $A_i$ have modulus one
and $\Delta_v\Delta_w A_i$ be constant for $v,w\in R_0$. Put
\[
           F_i(x)=\sum_{\chi\in\chi_i\Gamma} K(\chi) A_i(\chi)\chi(x).
\]
Then
\begin{equation}\label{eq:collect}
 \mathbb E_{x\in G}\left(\sum_{i\in I}|F_i(x)|^2\right)^2
 \ll B^{o(1)}|\Gamma|^2\sqrt{Bb}\,
         |I|\left(\sum_{s\in X/\Gamma} n_s^2\right)^{1/2}.
\end{equation}
\end{lemma}

\begin{proof}
Where both shifts are nontrivial use Lemma~\ref{lem:hyp}.
Otherwise the second difference is a product of two translates
of $|K_\ell|^2$. This function is one except at the trivial
character, where it is $\ell^{-2}$. Its Fourier coefficients
have absolute sum at most two, those of the product at most four.

Put $f_i=K A_i$ on $\chi_i\Gamma$ and
\[
 C(v)=\sum_i\sum_{\chi\in\chi_i\Gamma}\Delta_v f_i(\chi)
                            \qquad(v\in\Gamma).
\]
Parseval identifies the left side of \eqref{eq:collect} with
$\sum_{v\in\Gamma}|C(v)|^2$. After translating each coset to $\Gamma$, each summand in
$C$ is the autocorrelation of the corresponding translated
function. Its Fourier coefficients are nonnegative, being
proportional to squared moduli. The same holds for $|C|^2$ by convolution. Averaging
over a subgroup retains at least the constant coefficient. Hence
\[
 \mathbb E_{v\in\Gamma}|C(v)|^2
                      \le\mathbb E_{v\in R_0}|C(v)|^2.
\]
For $v\in R_0$ average in $C(v)$ over translates
$\chi\mapsto\chi w$, $w\in R_0$. Cauchy's inequality in $i,\chi$
costs $|I||\Gamma|$. Open the square and translate by the inverse
of the second shift. The ratio of shifts is uniform on $R_0$.
By the hypothesis on $A_i$, \eqref{eq:collect} has left side
at most
\begin{equation}\label{eq:deltacol}
 |\Gamma|^2|I|\,\mathbb E_{v,w\in R_0}
 \left|\sum_i\gamma_i(v,w)
     \sum_{\chi\in\chi_i\Gamma}\Delta_w\Delta_v K(\chi)\right|
\end{equation}
with $|\gamma_i(v,w)|=1$.

For fixed shifts put $B=gd$, with $d$ the product of primes
where at least one shift is trivial. Let $\Gamma_g$ be the
projection to $X_g$, with kernel of order $J$. In the Chinese
remainder factorization of $K$ the extra character disappears
after two differences. Write $F$ for the $g$-part of the
second difference. Expand the $d$-part in Fourier characters
at cost $4^{\omega(d)}$. A character $\delta$ on $X_d$ sums
to zero on the kernel unless trivial there. In the latter
case its pullback to $\Gamma$ descends to $\Gamma_g$.
Extend to $\widetilde\delta$ on $X_g$. Then
\begin{align*}
 \sum_i\gamma_i\sum_{\chi\in\chi_i\Gamma}F(\chi_g)\delta(\chi_d)
     &=J\sum_{\theta\in X_g} F(\theta)\widetilde\delta(\theta)
                                  c(\theta\Gamma_g),\\
 c(s)&=\sum_{i:\,\chi_{i,g}\in s}\gamma_i
       \frac{\delta(\chi_{i,d})}{\widetilde\delta(\chi_{i,g})}.
\end{align*}
The fibres of $X/\Gamma\to X_g/\Gamma_g$ have size
$|X_d|/J\le d/J$. Cauchy's inequality within each fibre gives
$\sum_s|c(s)|^2\le(d/J)\sum_s n_s^2$. On the quotient, Parseval
and Cauchy's inequality give
$\sum_\nu|\widehat c(\nu)|\le(\sum_s|c(s)|^2)^{1/2}$.
Thus completion on $X_g$ by \eqref{eq:hyp} bounds the absolute
value in \eqref{eq:deltacol} by
\[
 4^{\omega(B)}J\sqrt g\left(\frac dJ\sum_s n_s^2\right)^{1/2}
             =4^{\omega(B)}\sqrt{BJ}\left(\sum_s n_s^2\right)^{1/2}.
\]

Let $L_d$ be the size of the projection of $R_0$ to $X_d$, and
$C_0$ the image under $\pi$ of the kernel of $\Gamma\to\Gamma_g$.
Every element of $C_0\cap T_0$ lifts to $R_0$ with support in
$d$. Thus $|C_0|\le L_d^2$ and $J\le bL_d^2$.
Write $d=d_1d_2$ by assigning each prime of $d$ to a shift
trivial there. Independence gives probability
$1/(L_{d_1}L_{d_2})\le1/L_d$ for the prescribed trivialities.
Each prime of $B$ lies in $d_1$, in $d_2$ or outside $d$.
Thus $\mathbb E_{v,w}L_d\le3^{\omega(B)}$, which proves the
lemma by \eqref{eq:deltacol}.
\end{proof}

\subsection{The principal-unit fibres}

\begin{lemma}\label{lem:labels}
Let $P$ be odd, $t=\operatorname{rad}(P)$ and
$T=\prod_{p\parallel P}p$. If $Y$ is a coset of a subgroup
of $G_P$ and reduction modulo $t$ is injective on $Y$, then
\[
           E_P(Y)\ll P^{o(1)}t^{3-\rho}T^\rho .
\]
\end{lemma}

\begin{proof}
Translate to a subgroup by multiplication. For $P>1$ take
the largest prime $p\mid P$ and write $p^l\parallel P$.
The group order divides $\prod_{\ell\mid t}(\ell-1)$ by
injectivity modulo $t$, and hence is prime to $p$. Thus the
projection modulo $p^l$ injects under reduction modulo $p$.
The kernel still injects under reduction at the remaining primes.
If $l\ge2$ reduce to $p^2$. The local energy is
$O(p^{3-\rho}\log(2p)^C)$ by the choice of $\rho$. For $l=1$ use $p^3$.
These bounds multiply. Write the energy as the normalized
fourth moment of an additive Fourier sum. Orthogonality at
$p^l$ leaves the additive quadruples of the projection. The
four remaining sums are over multiplicative cosets of the same
kernel, so H\"older bounds their normalized product sum by its
energy. Iterate down to $P=1$, absorbing the constants and
logarithms into $P^{o(1)}$.
\end{proof}

\begin{proof}[Proof of Theorem~\ref{th:mix}]
In the fourth moment normalize each variable by its modulus,
even on units. Extending a nonnegative sum to all residues
then costs no factor.

\emph{The square roots.}
After fixed rescalings the Kloosterman sums at $B,Q$ have
independent unit arguments by the Chinese remainder theorem.
At odd prime powers in $Q$ use \eqref{eq:roots}. If
$1\le v_2(q)\le7$, partition $U$ by its dyadic coordinate.
Each part is a translate of the odd kernel, whose intersection
size is at most $a$. By the triangle inequality the fourth
moment costs at most an extra $64^4(4\sqrt2)^4$ for the parts
and the dyadic factor. Thus take $Q$ odd or divisible by $2^8$.

For $2^n\parallel Q$, $n\ge8$, the formula is
\[
  \operatorname{Kl}_{2^n}(b)
   =\sum_{v^2=b\bmod 2^n} e_{2^n}(2v)
      \begin{cases}
       (1+i^v)/2& n\text{ even},\\
       e_8(v)/\sqrt2& n\text{ odd}.
      \end{cases}
\]
Put $j=\lfloor n/2\rfloor$. Summing over the $2^j$ lifts of
each unit modulo $2^{n-j}$ leaves those with square $b$ modulo
$2^j$, with multiplier $1$ or $1/\sqrt2$ according to parity.
These exist just when $b\equiv1\bmod8$. For an exact root $r$
take representatives $v+2^{j-1}l$, where $v=r,-r$ and
$0\le l<2$ or $0\le l<4$, respectively. Since
\[
      v+h+b/(v+h)=2v+h^2/(v+h)\pmod {2^n},
\]
their phases relative to $e_{2^n}(2v)$ are $i^{l^2v}$ or
$e_8(l^2v)$. For even $n$ the two terms sum to $1+i^v$.
For odd $n$ the four sum to $1+e_8(v)-1+e_8(v)=2e_8(v)$,
before multiplication by $1/\sqrt2$. Each sign accounts for
two exact roots differing by $2^{n-1}$, giving the formula.

Partition the argument at $Q$ into $O(2^{\omega(q)})$ square
classes. On one class write it as $bv^2$ with $b$ fixed and
$v\in G_Q$, repeating each term $|\ker(v\mapsto v^2)|$ times.
Put
\[
  \mathcal C=\{(z,w)\in G_B\times G_Q:(z,w^2/b)\in U\}.
\]
At $2$ partition further by $w\bmod8$, at cost at most $4^3$
by H\"older. Each nonempty part, still denoted by $\mathcal C$,
is a coset by the homomorphism $(z,w)\mapsto(z,w^2)$.
For $(z,u)\in U$ the square roots of $bv^2u$ are precisely $vw$
with $w^2=bu$. The dyadic weight of $vw$ is common to the part,
and each odd-prime weight in $w$ is a character. Absorb the
unit rescalings into $v$ and remove a common factor of modulus
at most one. This leaves
\begin{equation}\label{eq:mixsum}
      \sum_{(z,w)\in\mathcal C}\alpha(z,w)
                    \operatorname{Kl}_B(xz)e_Q(2vw)
      \qquad (x\in G_B,\ v\in G_Q),
\end{equation}
with fourth moment normalized by $BQ$. Here $\alpha$ is the
product of $\beta(z,w^2/b)$ with the odd-prime characters.
Translated to the subgroup it is a character times a fixed
scalar of modulus one.

\emph{The fibres.}
Index by $d=w\bmod t$. For each label $d$ choose $(z_d,w_d)$
in its fibre. The fibre is $(z_d,w_d)\mathcal L$ for a subgroup
$\mathcal L$ independent of $d$. For $(z,h)\in\mathcal L$,
$h$ is a principal unit at each odd $p\mid Q$ and lies in
$1+8\Z/2^n\Z$ at $2$ if present. The kernel of projection to
$G_B$ has order $e\le2a$. Indeed $(1,h^2)\in U\cap W$ there.
Squaring is injective on the odd principal units. At $2$
the kernel is $\{1,1+2^{n-1}\}$, since $v_2(h+1)=1$ for
$h\equiv1\bmod8$.

Let the projection of $\mathcal L$ to $G_Q$ have order
$M=\prod_{p^n\parallel Q}p^{k_p}$. It is a product of the
subgroups $1+p^{n-k_p}\Z/p^n\Z$, since the groups of principal
units just used are cyclic of relatively prime orders.
Here $k_p\le n-1$, and $k_2\le n-3$ at $2$. Put
\[
 S=\prod_{p\mid M}p,\qquad
 T=\prod_{\substack{p^n\parallel Q,\ p\text{ odd}\\k_p=n-1}}p.
\]
Then $T\mid S$, $M\le|\mathcal L|\le eB$, and there are at most
$eB/M$ choices for $z$ in a fibre when $w$ is given.

\emph{Energy of the labels.}
Let $Q'$ be the odd part of $Q/M$. Since $h\equiv1\bmod Q'$
for $(z,h)\in\mathcal L$, the second coordinate of
$\mathcal C$ projects to the coset $\{w_d\bmod Q'\}_d$.
These residues are distinct modulo $t$, which divides $Q'$.
The number of quadruples with
$w_{d_1}+w_{d_2}=w_{d_3}+w_{d_4}\bmod Q'$ is
\begin{equation}\label{eq:denergy}
                        \ll q^{o(1)} t^{3-\rho}T^{\rho}.
\end{equation}
Indeed use Lemma~\ref{lem:labels} with $P=Q'$.
A prime of $Q'$ has exponent one exactly when it divides $T$.

\emph{An estimate for a single fibre.}
For $v\equiv y\bmod M$ extract the phase $e_Q(2vw_d)$
from the fibre at $d$. Put $\alpha_d(z,h)=\alpha(z_dz,w_dh)$.
The remaining sum is
\[
 F_d(x,y)=\sum_{(z,h)\in\mathcal L}
 \alpha_d(z,h)\operatorname{Kl}_B(xz_dz)
 e_Q(2y w_d(h-1)).
\]
This depends only on $y\bmod M$ since $Q/M\mid h-1$. It satisfies
\begin{equation}\label{eq:Fsup}
 \max_{x,y}|F_d(x,y)|\le e\sqrt{BM/S},
 \qquad
 \frac1{BM}\sum_{\substack{x\in G_B\\y\bmod M}}
       |F_d(x,y)|^2\le 2|\mathcal L|\le 2eB.
\end{equation}

Expand $e_Q(2yw_d(h-1))$ in characters on the projection to
$G_Q$. The coefficients have absolute sum at most
$\mathscr H(\mathbf k)^{1/2}$, where
\begin{equation}\label{eq:Hk}
 \mathscr H(\mathbf k)=\prod_{p^n\parallel Q}p^{\max(0,2k_p-n)}
 \le M/S .
\end{equation}
At $p^n$ the function is $e_{p^n}(c'(h-1))$, a character if
$2k_p\le n$. Otherwise translation by
$h_0\in1+p^{k_p}\Z/p^n\Z$ multiplies it by
$e_{p^n}(c'(h_0-1))$ since $(h_0-1)(h-1)=0\bmod p^n$.
This leaves at most $p^{2k_p-n}$ coefficients. Apply Parseval
and Cauchy's inequality.

For each resulting character of $\mathcal L$, summing over the
kernel of projection to $G_B$ gives zero or $e$ times a character
on the image. Summation against $\operatorname{Kl}_B$ on a coset
costs at most $\sqrt B$. Indeed average over the extensions to
$G_B$ and use $|K(\chi)|\le1$. This gives the pointwise bound
$e\sqrt{B\mathscr H(\mathbf k)}$ before the last inequality
in \eqref{eq:Hk}.

Write $F_d(x,y)=\sum_z u_z(y)\operatorname{Kl}_B(xz_dz)$.
As in Lemma~\ref{lem:four}, multiplicative Parseval gives
\[
  \frac1B\sum_{x\in G_B}|F_d(x,y)|^2
  \le \sum_{z\in G_B}|u_z(y)|^2 .
\]
For fixed $z$ expand $|u_z(y)|^2$ and average over $y$.
Orthogonality requires $2w_d(h-h')=0\bmod Q$, leaving at most
two $h'$ for each $h$. Summation over $z$ proves
\eqref{eq:Fsup}. Consequently,
\[
 \frac1{BM}\sum_{\substack{x\in G_B\\y\bmod M}}
       |F_d(x,y)|^4
 \ll e^3B^2\mathscr H(\mathbf k)\le e^3B^2M/S.
\]

Extend the $v$-sum in \eqref{eq:mixsum} to all residues.
In the fourth moment the average over the lifts of $y\bmod M$
imposes $w_{d_1}+w_{d_2}=w_{d_3}+w_{d_4}\bmod Q'$ and possibly
a dyadic congruence, independently of $y$. Take absolute values,
drop the dyadic congruence and apply H\"older jointly in $x,y$
for each quadruple. By \eqref{eq:denergy} the normalized fourth
moment is
\begin{equation}\label{eq:mix1}
 \ll q^{o(1)}t^{3-\rho}T^\rho e^3B^2\mathscr H(\mathbf k)
 \le q^{o(1)}t^{3-\rho}T^\rho e^3B^2 M/S.
\end{equation}

\emph{The average over several fibres.}
The bound \eqref{eq:mix1} suffices in Theorem~\ref{th:dist}.
For \eqref{eq:mix} return to \eqref{eq:mixsum} and retain
$(y,M)=1$ since $v$ was a unit. Keep the denominator $M$.
Let $P,Z$ be the projections of $\mathcal L$ to $G_Q,G_B$,
respectively, and put $E=\{h:(1,h)\in\mathcal L\}$, of order
$e$. For a subset $I$ of labels let $m_s(I)$ count the members
with $w_d\equiv s\bmod T$. The required bound is
\begin{equation}\label{eq:fibres}
 \frac1{BM}\sum_{x\in G_B}\sum_{y\in G_M}
       \left(\sum_{d\in I}|F_d(x,y)|^2\right)^2
 \ll q^{o(1)} e^3 B^{5/2}
                      |I|\left(\sum_s m_s(I)^2\right)^{1/2}.
\end{equation}

For fixed $y$ expand $f_d(h)=e_Q(2y w_d(h-1))$ on $P$.
At each nontrivial local factor use Lemma~\ref{lem:phase}
with $l=n-k_p$ and $j=n$ at odd $p$. At $2$ one has
$l=n-k_2\ge3$ and $j=n-1$. These exponents follow from
$(y,M)=1$. Thus $\Omega,T'$ are independent of $y,d$.
Put $H=|\Omega|$, $\Omega_0=\Omega\cap E^\perp$,
$h_0=|\Omega_0|$ and $E_0=E\cap\Omega^\perp$. By duality
\begin{equation}\label{eq:e0}
               e_0:=|E_0|=e h_0/H.
\end{equation}
Indeed the restrictions of $\Omega$ to $E$ form a group of order
$H/h_0$ with annihilator $E_0$.

Write $\alpha_d=c_d\alpha_0$ with $\alpha_0$ a character of
$\mathcal L$ independent of $d$. Summing over $E$ retains just
those frequencies $\nu$ of $f_d$ with
$\nu(h)=\overline{\alpha_0(1,h)}$ on $E$. Call $d$ active if
any remain. They then form a coset of $\Omega_0$.
Each character $\alpha_0(z,h)\nu(h)$ descends to $Z$.
Different $\nu$ give different characters since $\mathcal L$
projects onto $P$.

Take all $b=[G_B:Z]$ extensions of each character to $G_B$.
Together they form a coset of a fixed subgroup
$\Gamma\le X=\widehat G_B$. Its elements extend the characters
on $Z$ induced by $(z,h)\mapsto\omega(h)$, $\omega\in\Omega_0$.
The map to $\omega$ is onto, with kernel the $b$ characters
trivial on $Z$. Thus $|\Gamma|=b h_0$. With
$T_0=T'\cap\Omega_0$, the product version of
Lemma~\ref{lem:phase} gives $|C|\le|C\cap T_0|^2$ for all
$C\le\Omega_0$.

Averaging over the $b$ extensions imposes the restriction to
$Z$. For each frequency the sum over $E$ contributes $e$ and
$|\widehat f_d(\nu)|=H^{-1/2}$. Since
\[
 \sum_{z\in G_B}\chi(z)\operatorname{Kl}_B(xz_dz)
                   =\sqrt B\,K(\chi)\bar\chi(xz_d),
\]
$F_d(x,y)$ is, up to a scalar of modulus one, $e\sqrt{B/H}/b$
times the sum in Lemma~\ref{lem:collect} at $x^{-1}$.
The phases $\sqrt H\,\widehat f_d(\nu)\bar\chi(z_d)$ have
constant second differences for shifts mapping to $T_0$ by
Lemma~\ref{lem:phase}.
If two of the cosets of $\Gamma$ coincide, a common extension
determines the same $\nu$ on $P$. At $p\mid T$ the local principal
group is full. On its last subgroup $1+p^{n-1}\Z/p^n\Z$ the
supported characters agree with the phase itself. Thus equality
forces $w_d\equiv w_{d'}\bmod p$ since $p\nmid 2y$.

Let $I_y$ be the active labels of $I$. Apply Lemma~\ref{lem:collect}
to $I_y$, using $|\Gamma|=b h_0$. At fixed $y$ the average in
$x$, with denominator $B$, is at most
\[
 q^{o(1)} e^4 B^{5/2} (h_0/H)^2 b^{-3/2}
               |I_y|\left(\sum_s m_s(I_y)^2\right)^{1/2}.
\]
Grouping by $w_d\bmod T$ can only increase the sum of squared
multiplicities. Activity requires
$f_d|_{E_0}=\overline{\alpha_0(1,\cdot)}|_{E_0}$.
The character $z\mapsto e_Q(2w_d(z-1))$ on $E_0$ has kernel
of size at most two, by $2(z-1)=0\bmod Q$. Its order divides
$M$ and is at least $e_0/2$. Thus at most $2M/e_0$ choices of
$y$ activate a label. Requiring only the first member of each
ordered pair to be active gives
\[
 \frac1M\sum_{y\in G_M}|I_y|^2\le\frac{2|I|^2}{e_0},\qquad
 \frac1M\sum_{y\in G_M}\sum_s m_s(I_y)^2
 \le\frac2{e_0}\sum_s m_s(I)^2 .
\]
Cauchy's inequality in $y$ therefore saves a factor $e_0$
up to an absolute constant. By \eqref{eq:e0},
$e^4(h_0/H)^2/e_0=e^3 h_0/H\le e^3$. This proves \eqref{eq:fibres}.

\emph{Combining the fibres.}
Extend to all $v=y+Ml$, $y\in G_M$, $l\bmod Q/M$, which
only enlarges the moment. For fixed $y$ and dyadic component
of $l$, average over $l\bmod Q'$. Since $2$ is a unit modulo
$Q'$, the phases $e_{Q/M}(2l w_d)$ give a sum of the form
\[
                 \sum_d \gamma_d F_d(x,y)e_{Q'}(u r_d),
        \qquad r_d=w_d\bmod Q',
\]
with $u$ uniform modulo $Q'$ and $|\gamma_d|=1$ independent of
$u$. The labels $r_d$ form the coset $Y$ of \eqref{eq:denergy}.
Let $m(z)$ be the multiplicity of $z$ in $Y-Y$. Parseval on
the square of the absolute value and Cauchy's inequality for
each difference bound the fourth moment in $u$ by
\[
 \sum_{d,d'}m(r_d-r_{d'})|F_d|^2|F_{d'}|^2
   =\sum_{v'\bmod Q'}\left(\sum_{d\in I_{v'}}|F_d|^2\right)^2,
 \qquad I_{v'}=\{d:r_d-v'\in Y\}.
\]
Indeed $m(r_d-r_{d'})$ counts the sets $I_{v'}$ containing
both labels. The sets are independent of $y$. By
\eqref{eq:fibres} and Cauchy's inequality in $v'$, apart
from $q^{o(1)}e^3B^{5/2}$ the bound is
\[
 \left(\sum_{v'} |I_{v'}|^2
                \sum_{v',s} m_s(I_{v'})^2\right)^{1/2}.
\]
The first count is the energy of $Y$. The second counts equal
differences with the first pair congruent modulo $T$, hence
also the second pair. There are at most $T^2$ choices for the
two residues. Since $p\parallel Q'$ at each $p\mid T$, the
fibres modulo $Q'/T$ are cosets of the same kernel and inject
modulo $t/T$. Every prime in $Q'/T$ occurs at least twice.
Lemma~\ref{lem:labels} gives energy $\ll q^{o(1)}(t/T)^{3-\rho}$
for each fibre. Cauchy's inequality gives the same bound for
equal differences between two fibres. Thus the last display is
\[
 \ll q^{o(1)}
       \left(t^{3-\rho}T^\rho\cdot T^2(t/T)^{3-\rho}\right)^{1/2}
       =q^{o(1)}t^{3-\rho}T^{\rho-1/2}.
\]
Finally $T\mid t$, $T\mid M$, $M\le2aB$ and $T\mid T_*(q,a)$
since $p^{n-1}\mid M$ at every $p\mid T$. Together with
$e\le2a$ this proves \eqref{eq:mix}.
\end{proof}

\section{Nonvanishing for a fixed form}\label{sec:conclude}
We apply the fourth-moment estimates to prove nonvanishing for a fixed form, allowing the conductor of the twist to share primes with the level.
At a prime of the level, the dependence of a cusp expansion
on the numerator restricts the character kernel to a subgroup
of bounded index. The moment bounds hold on such subgroups.

\subsection{Two bounds for the same moment}
Separate the primes by multiplicity, including $2$, and write
\[
 q_1=\prod_{p\parallel q}p,\qquad
 q_2=\prod_{p^2\mid q}p,\qquad q_1q_2=\operatorname{rad}(q).
\]
Let $W$ be as in \S\ref{sec:mix}. The primitive character
$\xi$ is faithful on each group of odd principal units and
on $\langle5\rangle$ of order $2^{n-2}$ at $2^n$, $n\ge3$.
These orders are pairwise coprime. Thus $\xi$ is faithful
on $W$ and $U=\ker\xi^c$ satisfies $|U\cap W|\le c$.
Since $[G_q:W]\le q_1q_2$, including the factor at $2$,
one has $R\le c q_1 q_2$. Put
\begin{equation}\label{eq:choice}
 \mathscr B=\min\left\{
        \mathscr E,\ c^3q_1^{5/2}q_2^{3-\rho}
         \min\{2c q_1,T_*(q,c)\}^{\rho-1/2}\right\}.
\end{equation}
Theorem~\ref{th:energy} holds with $\mathscr B$ in place of
$\mathscr E$. Indeed both entries are at least $R^2$, and the
normalized fourth moment is $\ll q^{o(1)}\mathscr B$ by
Lemma~\ref{lem:four} and Theorem~\ref{th:mix}. These are the
only properties used. The same moment bound holds on every
subgroup of $U$ with any character as weight. The projections
and $D_p$ can only shrink, and $T_*(q,a)\mid T_*(q,c)$ for
$a\le c$.

\subsection{A change at a cusp}

Fix $g$ for the rest of the paper. For each $p^n\parallel q$
put the entire prime power in $B$ if $n\le v_p(N)$, and in
$Q$ otherwise. Thus $q=BQ$, $(B,Q)=1$, $B\mid N$. This use
of $B$ differs from that in \S\ref{sec:mix}. Write
$\xi=\theta\zeta$ with $\theta,\zeta$ primitive of conductors
$B,Q$. Only finitely many $B,\theta$ occur. Put
\[
  f(z)=\sum_{j\ge1}a_j\theta(j)e(jz),\qquad L=NB^2 .
\]
The primitive Gauss formula writes $f$ as a linear combination
of translates of $g$ by $a/B$. Conjugating $\Gamma_1(NB^2)$
by each translation gives integral matrices in $\Gamma_1(N)$.
Thus $f$ is cuspidal on $\Gamma_1(L)$. This upper level suffices
even if the primitive level drops. The normalized coefficients
and their Dirichlet inverse are $b_j\theta(j)$ and
$b_j^\#\theta(j)$.

Let $C_B$ be the conductor of the abelian extension
$K(\mu_{\varphi(B)})\cap\Q^{\rm ab}$ of $\Q$.
For $\zeta$ of order $d'$ use \eqref{eq:orbit} with
$c=(C_B,d')$.

By cyclotomic intersection each automorphism extends fixing
$K$ and the values of $\theta$. The same exponent acts on every
factor of $\zeta$. Thus $L(g,\xi,m)=0$ implies $L(f,\psi,m)=0$
throughout this average, by \eqref{eq:mellin} for $g$ and
$\theta\psi$. Use $G,U,R,\mathscr B,w$ at modulus $Q$, with
$c\ll_g1$.

Write $L=L_0 L_1$, with $L_1$ supported on the primes of $Q$
and $(L_0,Q)=1$, and put $U'=\{z\in U:z\equiv1\bmod L_1\}$.

\begin{lemma}\label{lem:cusp}
Let $\mathscr B\ge R^2$ bound the normalized fourth moment on
$U'$ with weight $\zeta|_{U'}$ up to $O_g(Q^{o(1)})$.
For example, one may take \eqref{eq:choice} at modulus $Q$.
Suppose $R\mathscr B\le Q^{1-\delta}$ for a fixed $0<\delta<1$.
With $M=Q^{\delta/16}$ and $\kappa_0$ as in \S\ref{sec:dual},
\[
 \mathcal A\left(L(f,\psi,m)
       \sum_{h\le M} b_h^\#\theta(h)\psi(h)\right)
                   =1+O_{g,\delta}(Q^{-\kappa_0}).
\]
\end{lemma}

\begin{proof}
The cusp expansion at denominator $Q$ depends on the numerator
only modulo $L_1$.
For $p^n\parallel Q$ one has $v_p(L_1)=v_p(N)<n$, so $L_1\mid Q$
and $p\mid Q/L_1$, also at $2$. For a unit modulo $Q$ choose a
lift $x$ and an integer $D_x$ with
\[
 x\equiv1\bmod L_0,\qquad D_x\equiv0\bmod L_0,\qquad xD_x\equiv1\bmod QL_1.
\]
Let $\gamma_x=\left(\begin{smallmatrix}x&(xD_x-1)/Q\\Q&D_x\end{smallmatrix}\right)$.
For fixed $Q$ its class modulo $L$ depends only on $x\bmod L_1$.
Indeed the upper right entry is zero modulo $L_1$ and $-Q^{-1}$
modulo $L_0$. Conjugating translation by $L_0$ by $\gamma_x$ gives
\[
     \begin{pmatrix}1-QxL_0&x^2L_0\\-Q^2L_0&1+QxL_0\end{pmatrix}
                    \in\Gamma_1(L).
\]
The period $L_0$ gives
\[
         (f|_{2m}\gamma_x)(z)
         =\sum_{j\ge1}A_j(x)e(jz/L_0),\qquad
         A_j(x)\ll_{g,\epsilon} j^{m-1/2+\epsilon}.
\]
Indeed $\Gamma(L)$ fixes $f$, so $(f|_{2m}\gamma_x)(L_0z)$
depends only on $f,L_0,\gamma_x\bmod L$. These data range over
a finite set as $B\mid N$ and $L_0\mid NB^2$. The form has
period one and is invariant under $\Gamma(LL_0)$, since conjugation
by $\operatorname{diag}(L_0,1)$ sends that group into $\Gamma(L)$.
Together these symmetries give $\Gamma_1(LL_0)$, which reduces
modulo $LL_0$ to translations. The rational changes of variable
preserve cuspidality. Expand in newforms and their degeneracy
translates~\cite[(4.4), p.~13]{Zy}. A translate $h(az)$
contributes only for $a\mid j$, with the $(j/a)$th coefficient
of $h$. The uniform bound follows from \eqref{eq:divisor}.

The determinant-one change of variable gives
\[
 f(x/Q+iy)=(-1)^m (Qy)^{-2m}
 (f|_{2m}\gamma_x)\left(-D_x/Q+i/(Q^2y)\right).
\]
As $D_x/L_0\equiv(L_0 x)^{-1}\bmod Q$, the phase is
$e_Q(-j/(L_0x))$. Splitting \eqref{eq:mellin} for $f,\psi$
with $XY=L_0m^2Q^2/(4\pi^2)$ gives the same direct
sum as before. In the dual sum the term at $j$, apart from
$(-1)^m L_0^m j^{-m}V_m(j/Y)$, is
\begin{equation}\label{eq:cusp}
 \frac1{\tau(\bar\psi)}\sum_{x\in G}\bar\psi(x) A_j(x)
                          e_Q(-j/(L_0x)).
\end{equation}
Here $1/(L_0x)$ denotes the modular inverse. If $p\mid(j,Q)$
then $L_1\mid Q/p$, so $A_j$ is constant on each fibre of
reduction to units modulo $Q/p$. The phase is constant there
since $p\mid j$. Primitivity makes $\psi$ nontrivial on the
kernel of reduction, hence the fibre sum is zero. This includes
powers of $2$ and odd primes occurring just once in $Q$.

For $(j,Q)=1$ extend $A_j$ by zero from $G_{L_1}$ to all residues
modulo $L_1$. Write $A_j(x)=\sum_{r\bmod L_1}a_{jr}e_{L_1}(rx)$.
The coefficients satisfy the same bound as $A_j$. Multiply
\eqref{eq:cusp} by $\psi(h)$ for a unit mollifier index $h$.
Since parity is fixed, $1/\tau(\bar\psi)=\tau(\psi)/(\zeta(-1)Q)$.
With Gauss variable $ux$ the average of the $r$th summand, apart
from $a_{jr}/\zeta(-1)$, is
\begin{align*}
 &\frac{1}{Q}\sum_{u\in G} w(hu)
       \sum_{x\in G}e_Q\big((u+rQ/L_1)x-j/(L_0x)\big)\\
 &\hspace{35mm}=\frac1{\sqrt Q}\sum_{u\in G}w(hu)
      \operatorname{Kl}_Q\big(-j(u+rQ/L_1)/L_0\big).
\end{align*}
Every prime of $Q$ divides $Q/L_1$, so $u+rQ/L_1$ is a unit.
For $z\in U'$ one has
\[
    vz+rQ/L_1\equiv(v+rQ/L_1)z\bmod Q,\qquad
    w(hvz)=\zeta(z)w(hv).
\]
Each coset $vU'$ therefore gives the sum of Lemma~\ref{lem:four}
on $U'$ with character $\zeta|_{U'}$ and argument
$-j(v+rQ/L_1)/L_0$, a fixed unit multiple of $j$.

The normalized fourth moment on $U'$ is
$\ll_g Q^{o(1)}\mathscr B$ by hypothesis. As
$[U:U']\le\varphi(L_1)=O_g(1)$, \eqref{eq:mass} gives
$\sum_{v\in G/U'}|w(hv)|\ll_g Q^{o(1)}$ uniformly in $h$.
There are $L_1$ terms in the Fourier expansion and
$L_0^m j^{-m}|a_{jr}|\ll_{g,\epsilon} j^{-1/2+\epsilon}$.
In \eqref{eq:lengths} replace $q,N$ by $Q,L_0$, retaining
$R=|U|$. The direct estimate uses $U$. On the dual side apply
Lemma~\ref{lem:fractions} to $U'$ since $|U'|^3\le R^3\le Q^{1-\delta}$.
The same H\"older bound gives \eqref{eq:dual-interval}
with $a=1/4$ and $C=(\mathscr B/(Q|U'|))^{1/4}$.
Since $|U'|\asymp_g R$, this bounds the dual sum by
$Q^{o(1)}\sqrt M(Y\mathscr B/(QR))^{1/4}+O_g(Q^{-2})
\ll_g Q^{-3\delta/32+o(1)}$.
This gives the assertion with the same choice of losses as in
\S\ref{sec:dual}.
\end{proof}

\subsection{The conductor and the order}

A further sufficient condition records the exponents at the
repeated primes. With $C_B$ as in the cusp calculation, set
$C_g=2\max_{B\mid N}C_B$ and put
\[
 T_g(q)=\prod_{\substack{p^n\parallel q,\ p\ \mathrm{odd},\ n\ge2\\
                           p^{n-1}\le C_g q_1}}p.
\]
For fixed $\eta>0$ and all sufficiently large $q$, nonvanishing follows if
\begin{equation}\label{eq:older}
 q\ge (q_1q_2)^\eta Z,\qquad
 Z=q_1^{7/2}q_2^{4-\rho}T_g(q)^{\rho-1/2}.
\end{equation}
This holds in particular if $q\ge(q_1q_2)^{7/2+\eta}$, and for
$\rho=1/2$ the two conditions coincide.

\begin{proof}[Proof of Theorem~\ref{th:conductor} and \eqref{eq:older}]
Apply Lemma~\ref{lem:cusp} with $c$ bounded in terms of $g$.
Since $|D_p|\le 2r_p$ at odd primes, the trivial energy bound gives
\[
 R\mathscr B\le 8^{\omega(Q)}R^4,\qquad
             R\ll_g Q/d'\ll_g q/d .
\]
Indeed $d\le\varphi(B)d'$. Also $R\le c q_1q_2$.
Each retained prime power has its original exponent, so
$T_*(Q,c)\mid T_g(q)$. Thus $R\mathscr B\ll_g Z$
by \eqref{eq:choice}. The order hypothesis gives
$R\mathscr B\ll_g q^{1-4\eta+o(1)}$ by the first estimate.
Under \eqref{eq:older}, $Z\le(q_1q_2)^{7/2}$ gives
$Z\le q^{7/(7+2\eta)}$. Since $Q\ge q/N$, in either case the
lemma applies with $\delta>0$ depending only on $\eta$.
\end{proof}

When all exponents are at least four, $q_1=1$ and $q\ge q_2^4$.
An elementary proof suffices. For odd $p$ the $p$-part of the
projection $A_p$ has order at most $p^{v_p(c)}$. Indeed no
smaller prime coordinate has order divisible by $p$. Thus $c$
kills the $p$-primary part of the local character value on
$U_{\le p}$, and the primitive character is faithful on the
principal units. The same bound holds for $D_p$ since squaring
preserves the $p$-part. Its tame subgroup has energy
$\ll p^{5/2}$ by reduction to $p^2$ and Corollary~\ref{cor:third}.
Decomposing into cosets costs at most $p^{4v_p(c)}$ by the
triangle inequality for the fourth norm of the additive Fourier
transform. At $2$ the same argument on $1+4\Z_2$ gives
$r_2\le2^{1+v_2(c)}$ allowing both signs. Hence
$R\mathscr E\ll_g Q^{o(1)}q_2^{7/2}\ll_g Q^{7/8+o(1)}$,
without the mixed moment.

The elementary constants in Theorem~\ref{th:energy} are computable.
For the bound $d_r(a)\le C_{r,\epsilon}a^\epsilon$ on the $r$-fold
divisor function take the product over
$\ell<r^{1/\epsilon}$ of the maxima of
$\binom{j+r-1}{r-1}\ell^{-j\epsilon}$ for $j\ge0$. Successive
ratios give a finite stopping rule. Larger primes cost nothing
since $d_r(\ell^j)\le r^j$. Both $2^{\omega(a)}$ and $a/\varphi(a)$
are bounded by $d_2(a)$. For fixed $C_0\ge1$ a bound for
$C_0^{\omega(q)}q^{-\epsilon}$ is $C_0$ raised to the number
of primes below $C_0^{1/\epsilon}$. Thus one can first fix the
spacing loss and product lengths in \S\ref{sec:dual}, then the
divisor losses. A numerical cutoff at prime moduli would also
require a numerical correlation constant in
\cite[Proposition 3.2 and (3.6)]{FGKM}. For fixed $g$ the
conductor of $K\cap\Q^{\rm ab}$ divides the absolute discriminant
of $K$ by the conductor--discriminant and tower formulas.

\subsection{One distinguished prime}

A depth condition at one prime permits arbitrary exponents
elsewhere. Keep $\operatorname{rad}(1)=1$ and $\rho$ as in
\S\ref{sec:mix}.

\begin{thm}\label{th:dist}
Fix $g$ and $0<\delta<1$. Suppose $q=p^nu$ with $p\nmid u$,
and put $D=\operatorname{rad}(u)$. If $p$ is sufficiently large in
terms of $g,\delta$, then
\begin{equation}\label{eq:rad}
 D^2\le p^{(1-\delta)n-(4-\rho)}
       \quad\Longrightarrow\quad L(g,\xi,m)\ne0.
\end{equation}
\end{thm}

\begin{proof}
The hypothesis implies $n\ge4$. In the cusp calculation call
the bounded part $B_0$. Since $p\nmid N$, the remaining modulus
$Q=q/B_0$ still contains $p^n$. Use $U,R,c$ at modulus $Q$.
As in \S\ref{sec:mix}, write $B$ and $t$ for the products of
odd primes in $Q$ occurring once and at least twice, respectively.
Thus $B\le D$, $R\le 2cBt$ and $c\ll_g1$.

For a vector $\mathbf k=(k_\ell)_{\ell^j\parallel Q,\,j\ge2}$ take
\[
 0\le k_\ell\le j-1,\qquad
 \prod_\ell\ell^{k_\ell}\le2cB,\qquad
 T=\prod_{\substack{\ell^j\parallel Q,\ \ell\ {\rm odd}\\ j\ge2,\ k_\ell=j-1}}\ell .
\]
An admissible majorant in Lemma~\ref{lem:cusp} is
\begin{equation}\label{eq:radcost}
 \min\left\{R^4,\,
  8c^3 B^2 t^{3-\rho}
  \max_{\mathbf k}\left(T^\rho
   \prod_{\substack{\ell^j\parallel Q\\ j\ge2}}
                    \ell^{\max(0,2k_\ell-j)}\right)\right\}.
\end{equation}
The first bound is pointwise by Lemma~\ref{lem:four}. For the
second use \eqref{eq:mix1} with \eqref{eq:Hk} at modulus $Q$.
Every subgroup of $U$ meets $W$ in at most $c$ elements.
Thus $e\le2c$, $M\le2cB$ on each part, uniformly in the
character. If $1\le v_2(Q)\le7$, the dyadic partition costs an
absolute constant and one may set $k_2=0$ when present.
The square classes and the at most $d_2(Q)$ vectors cost
$Q^{o(1)}$. Both entries are at least $R^2$ by $R\le2cBt$
and the zero vector in the second.

At the distinguished prime,
$p^{k_p}\le2cB\le 2cD<p^{n/2}$ by \eqref{eq:rad}. Hence $p$
does not divide $T$ and contributes no Fourier loss. Multiply the
second entry of \eqref{eq:radcost} by $R/Q$, using $R\le2cBt$.
The prime $p$ contributes $p^{4-\rho-n}$. Each other prime
$\ell$ contributes at most $\ell^2$. For a simple odd prime
this follows from $B^3/Q$. For an odd prime with exponent $j\ge2$
the exponent contributed is at most
\[
 (4-\rho)+\rho+\max(0,2k_\ell-j)-j\le 2.
\]
At $2$ the factor is bounded. Thus $R\mathscr B/Q\ll_g
p^{4-\rho-n}D^2\le p^{-\delta n}$ for the majorant
$\mathscr B$ in \eqref{eq:radcost}.

If $Q\le(pD)^8$, then $pD\le p^{n/2}$ by \eqref{eq:rad}.
Hence $Q\le p^{4n}$ and the saving is at least $Q^{-\delta/4}$
up to a fixed factor. Otherwise the first entry gives
$R^5\ll_g (pD)^5<Q^{5/8}$ up to a constant. In either case
apply Lemma~\ref{lem:cusp} with a smaller margin depending
only on $\delta$.
\end{proof}

\section{Composite conductors with restricted tame order}\label{sec:prod}

When every conductor exponent is at least two and the tame order satisfies the restriction in Theorem~\ref{th:prod}, a direct interval estimate gives nonvanishing. 

 Put $D=\operatorname{rad}(q)$ and let
$\mathcal W_q$ be the product of the principal units at odd
primes and the units congruent to $1$ modulo $4$ at $2$.
With $\mathcal T_q$ as in the introduction,
\[
  G_q=\mathcal T_q\times\mathcal W_q,\qquad
  |\mathcal W_q|=\begin{cases}
    q/D & q\ \text{odd},\\
    q/(2D)& q\ \text{even}.
  \end{cases}
\]
The principal group at modulus $4$ is trivial. Every primitive
character is faithful on $\mathcal W_q$ by the local assertions
and coprimality of the orders. The common divisor in
\eqref{eq:pure} limits the number of principal components in
the character kernel.

Near $q=D^3$ the complete fourth moment alone can be too large
on the longest dual intervals. Once their length exceeds
$\sqrt q$, at least one of two complementary factors of $q$
has run through a full period. If one prime cube accounts for
most of $q$, the other factor gives a periodic weight in the
ratio count.

\begin{lemma}\label{lem:prod}
Let $V\le\mathcal T_q$ and let $\beta$ be a character of $V$.
On units put
\[
 K_q(x)=\sum_{u\in V}\beta(u)\operatorname{Kl}_q(xu)
\]
and extend by zero elsewhere. If $0<\delta\le1/20$ and
$q\ge D^{3+\delta}$, then, with $\zeta=\delta/1000$,
\begin{equation}\label{eq:shortprod}
 \frac1{\sqrt{qJ}}\sum_{j\le J}|K_q(aj)|\ll_\delta q^{-\zeta}
                   \quad ((a,q)=1,\ 1\le J\le D^2q^\zeta)
\end{equation}
uniformly in $V,\beta$.
\end{lemma}

\begin{proof}
Average the extensions of $\beta$ to $\mathcal T_q$.
The average is $\beta$ on $V$ and zero elsewhere.
By the triangle inequality it suffices to take $V=\mathcal T_q$.

For a divisor $P$ of $q$ coprime to its complement use $K_P$
for the corresponding sum with the local components of $\beta$.
Take $K_1=1$. Put $r=\operatorname{rad}(P)$ and
$R_P=|\mathcal T_P|$, so $\varphi(r)\le R_P\le r$. Then
\begin{equation}\label{eq:kprod}
 \sum_{x\bmod P}|K_P(x)|^2\le PR_P,\qquad
 \sum_{x\bmod P}|K_P(x)|^4\ll P^{1+o(1)}r^{5/2}.
\end{equation}
The first bound is multiplicative Parseval as in Lemma~\ref{lem:four}.
For the second apply that lemma with weight $\beta$. Its proof
uses only the moduli of the weights on the lifts. At each odd
prime power $D_p$ is the Teichm\"uller group, so reduce to
$p^2$ and apply Corollary~\ref{cor:third}. At $2$ the local
group has order two. Also $|K_P|$ is constant on $\mathcal T_P$-cosets.

Temporarily suppress $q^{o(1)}$. Since $R_q^3\le D^3\le q$
and $JD\le D^3q^\zeta\le q$, \eqref{eq:var} and H\"older over
the cosets as in \S\ref{sec:dual} bound the fourth power of the
left side of \eqref{eq:shortprod} by
\[
   O\left(\frac{JD^{5/2}}{q R_q}\right)\ll\frac{JD^{3/2}}q .
\]
For $q>D^{7/2+\delta}$ this is
$\ll q^{\zeta-\delta/(7/2+\delta)}$, which suffices. Henceforth
$q\le D^{7/2+\delta}<D^4$. If $J\le\sqrt q$, the same fourth
power is $\ll D^{-\delta/2}$.

Suppose $J>\sqrt q$. Consider a factorization $q=AB$, $(A,B)=1$ with
\[
 r=\operatorname{rad}(A),\quad H=\operatorname{rad}(B),\quad
                    A\ge r^3,\quad B\le D^2.
\]
Then $D=rH$, and $|K_q(aj)|=|K_A(a'j)K_B(b'j)|$ for fixed units
$a',b'$ at $A,B$ respectively. At $B$ one has
\[
             \sum_{j\le J}|K_B(b'j)|^2\ll (J+B)H
\]
by periodicity. At $A$ the corresponding bound is $O(Jr)$
if $J\ge A$. For $J<A$ one has $A\ge2$ and
\begin{equation}\label{eq:partial}
 \sum_{j\le J}|K_A(a'j)|^2
                 \ll Jr+\sqrt{JA r^{3/2}} .
\end{equation}
Replace the coset multiplicities $m_C$ by $JR_A/A$. The
second moment in \eqref{eq:kprod} divided by $R_A$ bounds
the resulting term by $Jr$. For the difference use Cauchy's
inequality with \eqref{eq:var} and the fourth moment divided
by $R_A$, since $R_A^3\le A$ and $r/R_A=q^{o(1)}$.

By Cauchy's inequality in $j$, the term $Jr$ contributes
$\ll(J+B)D/q$ to the square in \eqref{eq:shortprod}. This is
$\ll q^\zeta D^{-\delta}$. The other term only occurs when
$J<A$, in which case $B<J$. Its contribution, squared again,
is at most
\begin{equation}\label{eq:spliterr}
 \frac{H^2J r^{3/2}}{AB^2}
                   \le q^\zeta\frac{D^4 r^{-1/2}}{AB^2}
\end{equation}
up to the suppressed factors and an absolute constant.
If $B\ge D$ the last expression is $\le q^\zeta D^{-\delta}$.
If $B<D$ and $A\ge r^4$, use $B\ge H^2$, hence $AB^2\ge D^4$
and $r>D^{1/2}$. The bound in this case is $q^\zeta D^{-1/4}$.

Let $B_0$ be the product of the prime powers of exponent two
or three. If $B_0\le D^2$, take $B=B_0$, so $A\ge r^4$.
Otherwise, if a subproduct $B$ lies in $[D,D^2]$, then $B\le H^3$
and $A=q/B\ge r^3 D^\delta$. Failing both choices, some factor
of $B_0$ exceeds $D^2$. Indeed, if all were below $D$, the first
partial product reaching $D$ would be below $D^2$. Such a
large factor must be a cube $p^3$. Take $A=p^3$. Then
\[
        B\le D^{3/2+\delta}<D^2,\qquad B\ge H^3 D^\delta.
\]
For $H\ge p^{1/4}$, \eqref{eq:spliterr} is at most
$q^\zeta p^{1/2} H^4/B^2\le q^\zeta D^{-2\delta}$.

Finally suppose $H<p^{1/4}$. Apply Cauchy's inequality over the
cosets of $\mathcal T_A$, using the complete second moment at
$A$ divided by $p-1$ (here $p>2$). Within each coset bound the
square of the sum of $|K_B(b'j)|$ by the number of terms times
the sum of squares. Thus the square in \eqref{eq:shortprod}
is at most
\[
 \frac1{BJ}
     \sum_{\substack{1\le j,j'\le J\\p\nmid jj',\ j/j'\in\mathcal T_A}}
                                |K_B(b'j)|^2 .
\]
This periodic weight has mean at most $H$. By \eqref{eq:period}
the bound becomes
\[
 \ll \frac H{\sqrt B}+\frac{JH}{p^2 B}
           +\frac DJ+\frac H{\sqrt p}
 \le D^{-\delta/2}+q^\zeta D^{-\delta}
                     +D^{-(1+\delta)/2}+p^{-1/4}.
\]
Since $p^3>D^2$, $p^{-1/4}<D^{-1/6}$. Restoring the suppressed
factors, in every case with $q\le D^{7/2+\delta}$ the fourth power
is $\ll q^{o(1)+2\zeta}D^{-\delta/2}$. Now $q<D^4$ and
$\delta=1000\zeta$ give \eqref{eq:shortprod}.
\end{proof}

\begin{proof}[Proof of Theorem~\ref{th:prod}]
Put
\[
 \delta_0=\min(\delta/2,1/20),\qquad \nu=\delta_0/1000,\qquad
 \kappa=\nu/8 .
\]
In the cusp calculation take $q=BQ$, $B\mid N$,
$\xi=\theta\zeta$ and $D'=\operatorname{rad}(Q)$. For large $q$
one has $Q\ge(D')^{3+\delta_0}$, since otherwise
$(D')^{3+\delta}\le q\le N(D')^{3+\delta_0}$ would bound $D'$
and hence $q$. Each retained local factor is unchanged.

Let $d'=\ord(\zeta)$, $c=(C_B,d')$ with $C_B$ as in the cusp
calculation, and $s_Q=\ord(\zeta|_{\mathcal T_Q})$, which divides $s$.
Faithfulness on $\mathcal W_Q$ gives
$R=|\ker \zeta^c|\le c|\mathcal T_Q|\le cD'$. Moreover
$w\in\mathcal W_Q$ occurs as the principal component of an
element of $U=\ker\zeta^c$ precisely when
$\zeta(w)\in\mu_c\mu_{s_Q}$. Consequently the number of such
components is
\[
 \big(|\mathcal W_Q|,\operatorname{lcm}(c,s_Q)\big)
                   \le c(s,q/D)\ll_g Q^{\nu/8}.
\]
For $U'$ as defined before Lemma~\ref{lem:cusp}, each nonempty fibre over such
a component is a coset of $U'\cap\mathcal T_Q$. Thus the
kernel sum on $U'$ is a sum of $O_g(Q^{\nu/8})$ translates
of those in Lemma~\ref{lem:prod}, with coefficients of modulus
one. Each translate scales $j$ by a fixed unit. Hence the lemma
with $\delta_0$ gives $O_{g,\delta}(Q^{-7\nu/8})$ on the left
of \eqref{eq:shortprod} at modulus $Q$ for this sum.

Take $\delta'=\nu/2$ and use
\[
 M=Q^{\delta'/16},\qquad X=Q^{2-\delta'/2}/R^2,\qquad
 Y=L_0m^2 R^2 Q^{\delta'/2}/(4\pi^2).
\]
Since $R\le cD'$ and $Q\ge(D')^{3+\delta_0}$, for large $Q$
\[
 R^3\le Q^{1-\delta'},\qquad
 YQ^{\delta'/4}\ll_g (D')^2 Q^{3\nu/8}\le(D')^2Q^\nu .
\]
The first inequality gives the direct main term one. The second
allows \eqref{eq:dual-interval} with $a=0$ and $C=Q^{-7\nu/8}$
by Lemma~\ref{lem:prod}. The dual is
$O_{g,\delta}(Q^{-7\nu/8+o(1)}\sqrt M)=o(1)$, as required.
\end{proof}

\section{Points over abelian fields}\label{sec:rank}
We use twist nonvanishing to determine the layers at which the Mordell–Weil groups stabilize and to bound the algebraic and analytic ranks.
Fix a presentation of $A$ as a quotient over $\Q$ of $J_1(N)$.
The twist convention matters at the ramified primes.

\begin{lemma}\label{lem:artin}
There is a finite list of weight-two newforms attached to $A$,
with multiplicities and all conjugates, such that for every
character $\nu$ of a finite abelian extension of $\Q$, viewed
also as a primitive Dirichlet character,
\[
             \ord_{z=1}L(A,\nu,z)
                 =\sum_g\ord_{z=1}L(g,\nu,z).
\]
Here the Euler factor at a good unramified prime $\ell$ is
twisted by $\nu(\ell)$. For the reciprocal convention replace
$\nu$ on the right by $\nu^{-1}$.
\end{lemma}

\begin{proof}
Up to isogeny $J_1(N)$ is a product of newform varieties with
the old-space multiplicities~\cite[Proposition 2.3, p.~46]{RT}.
Each is simple over $\Q$ \cite[Corollary 4.2, p.~51]{RT}.
Complete reducibility up to isogeny gives the list for $A$.
Over an algebraic closure of an auxiliary local field the
rational Tate module of each factor splits into irreducible
summands indexed by embeddings of its Hecke field
\cite[proof of Proposition 4.1, pp.~50--51]{RT}. On the dual
use inverse arithmetic Frobenius as in~\cite[(14.10.3), p.~240]{Ka}.

At a good prime $\ell$ unramified for $\nu$, let
$\alpha,\beta$ be the eigenvalues of arithmetic Frobenius
$\sigma_\ell$ on one Tate summand. On the dual,
$\sigma_\ell^{-1}$ has those same eigenvalues. Tensor the dual
by $\nu^{-1}$, with $\nu(\sigma_\ell)=\nu(\ell)$. Its Euler
polynomial is
\[
  (1-\nu(\ell)\alpha X)(1-\nu(\ell)\beta X)
    =1-\nu(\ell)a_\ell(g)X+\nu(\ell)^2\varepsilon_g(\ell)\ell X^2 ,
\]
where $\varepsilon_g$ is the nebentypus. This fixes the convention
for $L(A,\nu,z)$, with $X=\ell^{-z}$.

These polynomials agree almost everywhere with those of the
primitive twists. The global representations are semisimple,
so Chebotarev and Brauer--Nesbitt give an isomorphism as global
representations~\cite[\S14.6, p.~237]{Ka}. For a given $\ell$
choose the auxiliary residue characteristic different from
$\ell$. Restrict this isomorphism to a decomposition group and
then take inertia invariants. By~\cite[(14.10.3)--(14.10.5),
pp.~240--241]{Ka} the polynomial is that of the primitive
newform, with reciprocal roots of modulus at most $\sqrt\ell$.
For the coefficientwise twist the local factor is one at a
prime of the character conductor, even if it divides the level.
Elsewhere $\nu(\ell)$ multiplies each reciprocal root.
All changed factors are regular and nonzero at $1$.
\end{proof}

\subsection{Descent from character support}\label{sec:descent}

For a finite abelian extension $L/\Q$ with group $G$, the $\nu$-eigenspace
in $A(L)\otimes\C$ vanishes if $L(A,\nu,1)$ and $L(A,\nu^{-1},1)$
are nonzero. Indeed, for $I_\nu=\ker(\Z[G]\xrightarrow{\nu}\C)$,
Kato's Corollary 14.3(2) gives finiteness of $A(L)[I_\nu]$
\cite[p.~235]{Ka}. The two nonvanishing hypotheses allow either
reciprocity convention, and Lemma~\ref{lem:artin} accounts for
the Euler factors. By flatness the common kernel of the finitely
generated ideal $I_\nu$ commutes with tensoring by $\C$.

Let $\Q\subseteq K_0\subseteq K\subseteq\Q^{\rm ab}$ and suppose
$L(A,\nu,1)\ne0$ for every finite character of $\Gal(K/\Q)$ not
factoring through $K_0$. Put $T=A(\Q^{\rm ab})_{\rm tors}$, which
is finite by Ribet~\cite[Theorem 1, p.~315]{Rib} and Kronecker--Weber.
If the orders of the finite quotients of $\Gal(K/K_0)$ have only
prime divisors greater than $|T|$, then
\begin{equation}\label{eq:descent-support}
                 A(L)=A(L\cap K_0)\qquad(\Q\subseteq L\subseteq K).
\end{equation}
If $[L:\Q]<\infty$ let $H=\Gal(L/(L\cap K_0))$, a quotient of
$\Gal(K/K_0)$. The preceding criterion excludes all characters
nontrivial on $H$, so $H$ acts trivially on $A(L)\otimes\Q$.
It also acts trivially on $A(L)_{\rm tors}$ since its order is
prime to $|T|!$. Thus $\sigma P-P$ is torsion and is killed by
$\operatorname{ord}(\sigma)$, hence is zero. This proves
\eqref{eq:descent-support}; the infinite case follows by union.
If $[L:\Q]<\infty$ the same character support in Artin factorization
gives equality of the analytic ranks, without the torsion condition.

When $F/\Q$ is a finite abelian extension unramified at $p$, total
ramification in $\Q(\mu_{p^j})$ identifies
$\Gal(F_j/\Q)$ with $\Gal(F/\Q)\times(\Z/p^j\Z)^\times$.
A character not factoring through $F_{n-1}$, for $2\le n\le j$,
is thus a product $\theta\xi$ with $\operatorname{cond}(\xi)=p^i$,
$n\le i\le j$.

\begin{proof}[Proof of Theorem~\ref{th:groups}]
Let $M$ be the conductor of $F$ and $p\nmid M$. For each
$\theta\in\widehat{\Gal(F/\Q)}$ and each $g$ of
Lemma~\ref{lem:artin} let $g_\theta$ be the
the newform associated with the twist by $\theta$. These form a fixed finite list.
Their levels divide $NM^2$, even at common primes. Indeed the
coefficientwise twist belongs to $\Gamma_1(NM^2)$ by the
translation calculation in \S\ref{sec:conclude} with the
conductor of $\theta$ in place of $B$. Now use newform
decomposition~\cite[(4.4)]{Zy} and multiplicity one
\cite[\S2.3]{LW}.

Theorem~\ref{th:fixed} applies simultaneously to all $g_\theta$
for large $p$ and all $i\ge4$. For $\xi$ of conductor $p^i$
the factors of $L(g_\theta,\xi,z)$ and $L(g,\theta\xi,z)$
agree outside a finite set. At the finitely many primes where the Euler factors differ,
both factors are holomorphic and nonzero at $z=1$, by the
same bound on reciprocal roots as in Lemma~\ref{lem:artin}.
Thus $L(A,\theta\xi,1)\ne0$. Apply \eqref{eq:descent-support} to
$K=F_\infty$ and $K_0=F_3$ once $p>|T|$.
\end{proof}

\subsection{A varying base field}

Let $D$ be a squarefree positive integer prime to $p$, and
put $H=\Q(\mu_{D^\infty})=\bigcup_{b\ge1}\Q(\mu_{D^b})$.
Let $\rho$ be as in \S\ref{sec:mix}.

\begin{thm}\label{th:move}
Fix $A$ as above and $0<\delta<1$. For every sufficiently large
$p$ in terms of $A,\delta$ and every $n\ge4$ with
$D^2\le p^{(1-\delta)n-(4-\rho)}$, one has
\begin{equation}\label{eq:layer}
 A(L)=A\bigl(L\cap H(\mu_{p^{n-1}})\bigr)
 \qquad(\Q\subseteq L\subseteq H(\mu_{p^\infty})).
\end{equation}
The same assertion holds with $H$ replaced throughout by any
finite abelian extension $F/\Q$ whose conductor divides a power
of $D$.
If $[L:\Q]<\infty$, the analytic ranks agree in both cases.
\end{thm}

At $n=4$ and $\rho=1/2$ one may take $D\le p^{1/4-\eta}$ for fixed $\eta>0$,
by taking $\delta\le\eta/2$. There is no bound on $[F:\Q]$
or on the ramification at each prime of $D$.

\begin{proof}
For either choice of the base, the finite characters outside the
indicated layer have conductor $up^i$ with $\operatorname{rad}(u)\mid D$
and $i\ge n$, because the base is unramified at $p$.
Theorem~\ref{th:dist} applies to the fixed list of
Lemma~\ref{lem:artin}: its bound weakens with $i$ and depends
on $u$ only through its radical. The extension above the cutoff
is pro-$p$, so \eqref{eq:descent-support} applies for $p>|T|$.
\end{proof}

The intersection matters when a field $F$ is itself ramified
at $p$. Take $p$ sufficiently large, $\ell\equiv1\bmod p$ prime,
$\psi$ of order $p$ modulo $\ell$, and $\xi$ of conductor $p^n$
and order $p^{n-1}$. Let $F$ be cut out by $\psi\xi$.
For large $n$ take $D=\ell$ in Theorem~\ref{th:move}.
Then $\psi$ cuts out a subfield of $F(\mu_{p^\infty})\cap H$
but does not factor through $F(\mu_{p^{n-1}})$. Indeed cancelling
the last $p$-layer in a power of $\psi\xi$ requires the exponent
to be divisible by $p$, which also kills $\psi$.

\subsection{A rank bound by degree and conductor}

Let $C$ be a subfield of $\Q(\mu_q)$ of degree $b$, and assume
$q$ is prime to $\operatorname{disc}(F(A[2]))$. For a finite abelian extension \(L/\mathbf Q\), write $\rk_{\an}A(L)$ for
$\ord_{z=1}L(A/L,z)$. Then
\begin{equation}\label{eq:rankfield}
        \max\{\rk A(FC),\rk_{\an} A(FC)\}\ll_{A,F} b\log(2q).
\end{equation}
For the algebraic rank, put $B=F(A[2])$ and $L=BC$.
Kummer theory embeds $A(L)/2A(L)$ into $2\dim A$ copies of the
square classes of $L$ with even valuation outside the primes over
$2$ and the bad primes of $A$. Multiplication by $2$ on the
abelian scheme is finite \'etale outside these primes. The
$S$-unit theorem and the class group give dimension
$O_A([L:\Q]+\log h_L)$ for the space of square classes.
Minkowski's bound and counting ideals with $\zeta_L(2)$ give
$h_L\le|\operatorname{disc}L|\zeta(2)^{[L:\Q]}$. The discriminants
of $B,C$ are coprime, and $|\operatorname{disc} C|\le q^b$ by
conductor--discriminant. Thus $\log h_L\ll_{A,F}b\log(2q)$.

For the analytic rank, Artin formalism and Lemma~\ref{lem:artin}
give $O_{A,F}(b)$ primitive factors of level $O_{A,F}(q^2)$
by the twisting argument above. A weight-two newform of level
$D'$ has central order $O(\log(2D'))$ with an absolute constant.
At $3$ the Euler product has modulus bounded below by
$\prod_\ell(1+\ell^{-5/2})^{-2}>0$. Split the Mellin integral at
$y=(D')^{-1/2}$ and apply Fricke inversion on the lower part.
On $|z-3|\le5/2$ the two integrals have powers $y^{z-1}$
and $y^{1-z}$, with scalar of modulus $(D')^{1-\Re z}$ on
the latter. The Fourier series on both sides are bounded by
$\sum d_2(j)\sqrt j\exp(-2\pi j y)$, which is $O(y^{-3})$
for $y\le1$ and exponentially decreasing thereafter. The
reciprocal gamma factor is bounded on this disc, so the maximum
of the $L$-function is at most a fixed power of $2D'$.
Jensen's formula now gives the asserted order, each zero at
$1$ contributing $\log(5/4)$.

A collection of subfields $FC$ whose characters cover those
contributing to the rank gives an upper bound by the sum of
\eqref{eq:rankfield}, by eigenspace decomposition for the algebraic
rank and Artin factorization for the analytic rank.

\subsection{The size of the remaining components}
Put $\alpha_1=7/10$, $\alpha_2=3/7$ and $\alpha_3=1/7$.
For odd $p$ and $b\mid\varphi(p^i)$, let $C_{i,b}$ denote the
unique subfield of $\Q(\mu_{p^i})$ of degree $b$ over $\Q$.

\begin{proof}[Proof of Theorem~\ref{th:ranks}]
By Theorem~\ref{th:groups} only the first three exponents
remain. Apply Theorem~\ref{th:tame} to the fixed list $g_\theta$
with $0<\eta<\epsilon$. At conductor $p^i$, $1\le i\le3$, the
criterion in \S\ref{sec:descent} excludes tame orders
$s\ge p^{\alpha_i+\eta}$ for both ranks. A remaining character
factors through $FC_{i,s p^{i-1}}$, since its cyclotomic part
has order $s p^{i-1}$. The characters unramified at $p$ factor
through $F$. Apply \eqref{eq:rankfield} to these subfields as
in~\cite[\S3]{SSS}. For $j=1,2,3$ both ranks are
\[
 \ll_{A,F}
   \left(1+\sum_{i=1}^{j}p^{i-1}
       \sum_{\substack{s\mid p-1\\s<p^{\alpha_i+\eta}}}s\right)\log(2p)
 \ll_{A,F,\eta} p^{j-1+\alpha_j+\eta+o(1)} .
\]
This gives both bounds since $\eta<\epsilon$.
\end{proof}

\subsection{Several cyclotomic towers}

Keep $A,F$ as in Theorem~\ref{th:groups}. Let $D>1$ be squarefree
with set of prime divisors $S$. Write
$V=F(\mu_{D^\infty})=\bigcup_{j\ge1}F(\mu_{D^j})$ and let $V^0$
be the compositum over $F$ of the cyclotomic $\Z_p$-extensions
for $p\in S$. For $0<\eta<1/4$ and $\rho$ as in \S\ref{sec:mix} put
\[
 y_p=\frac{\log(D/p)}{\log p},\quad
 b_p=\lfloor 4-\rho+\eta+(2+\eta)y_p\rfloor,\quad
 b_p^0=\lfloor 3+\eta+(1+\eta)y_p\rfloor .
\]
Let $W$ be the compositum of the $F(\mu_{p^{b_p}})$ for
$p\in S$. Define $W^0$ using $b_p^0$ in place of $b_p$.

\begin{thm}\label{th:several}
If every prime dividing $D$ is sufficiently large in terms of
$A,F,\eta$, then
\[
 \begin{array}{ll}
 A(L)=A(L\cap W)       &(\Q\subseteq L\subseteq V),\\
 A(L)=A(L\cap W^0)      &(\Q\subseteq L\subseteq V^0).
 \end{array}
\]
If $[L:\Q]<\infty$, the two analytic ranks in each equality also agree.
For every $\epsilon>0$ the ranks satisfy
\[
 \rk A(V)\ll_{A,F,\epsilon}D^{7/2+\epsilon},\qquad
 \rk A(V^0)\ll_{A,F,\epsilon}D^{2+\epsilon}.
\]
The same bounds hold for the analytic ranks over number fields
contained in $V$ and $V^0$, respectively. Here the prime cutoff may depend also
on $\epsilon$.
\end{thm}

\begin{proof}
Take the primes of $S$ larger than $|T|$ in \S\ref{sec:descent}
and all primes dividing $\operatorname{disc}(F(A[2]))$ or the
levels of the fixed $g_\theta$. At a finite stage the characters are
$\theta\xi$, with $\xi$ of conductor $q=\prod_{p\in S}p^{n_p}$,
$n_p\ge0$. If $n_p>b_p$, put $y=\log(D/p)/\log p$. Then
\[
             n_p>4-\rho+\eta+(2+\eta)y .
\]
Choose $0<\delta<1$ small enough that
$(1-\delta)(4-\rho+\eta)>4-\rho$ and
$(1-\delta)(2+\eta)>2$. Since
$\operatorname{rad}(q/p^{n_p})\mid D/p$, this gives
\eqref{eq:rad} with $n=n_p$ for every $g_\theta$.
In $V^0$ the cyclotomic characters are trivial on the
Teichm\"uller subgroups. Hence $q_1=1$. If $n_p>b_p^0$, then
\[
  \log(q_2^{3+\eta}/q)\le
      (3+\eta-n_p)\log p+(1+\eta)\log(D/p)<0,
\]
since every other positive exponent is at least two.
As $s=1$, the gcd in \eqref{eq:pure} is one and
Theorem~\ref{th:prod} applies.

The two sets of characters excluded this way are precisely those
not factoring through $W$ or $W^0\cap V^0$, respectively.
Nonvanishing is uniform in $S$. Since $b_p,b_p^0\ge1$, the
extensions above both cutoffs have finite quotients with orders
supported on $S$. Apply \eqref{eq:descent-support}.

For ranks, group constituents by the conductor $q$ of $\xi$.
Apart from $q=1$, Theorem~\ref{th:conductor} leaves only
$q<(q_1q_2)^{7/2+\eta}\le D^{7/2+\eta}$ since $q_1q_2\mid D$.
In $V^0$, Theorem~\ref{th:prod} gives $q<q_2^{3+\eta}$.
All these character spaces for a given $q$ lie in the invariants
of the subgroup fixing $F(\mu_q)$. In $V^0$ use the compositum
over $F$ of the degree $p^{n_p-1}$ layers for $n_p\ge2$.
The degree of the cyclotomic part over $\Q$ is at most
$q\le D^{7/2+\eta}$ in the first case, and at most
$q/q_2\le D^{2+\eta}$ in the second. Use \eqref{eq:rankfield}
for each such field, with a bounded contribution from $q=1$.

It suffices to sum these bounds, even if some spaces occur more
than once. For every $u>0$ the number of integers $q\le D^5$
supported on $S$ is at most
\[
 D^{5u}\prod_{p\mid D}(1-p^{-u})^{-1}=D^{5u+o(1)}.
\]
For fixed $u$ the product estimate follows by absorbing each
sufficiently large prime factor into $p^\nu$ for arbitrary $\nu>0$.
The nonvanishing criteria also apply with any smaller
positive margin. Choose that margin and $u$ sufficiently small
in terms of $\epsilon$ and absorb the logarithm.
\end{proof}

\section*{Disclosure} The authors used ChatGPT (OpenAI) and Claude Fable (Anthropic) to locate relevant literature, check mathematical arguments and improve the exposition of the paper. These tools also suggested simplifications to some of the authors' original proofs. The authors independently verified all mathematical arguments and references and take full responsibility for the content of the paper.

\appendix
\section{Sharper exponents}\label{sec:sharp}

The exponents $3/7$ and $1/7$ of Theorem~\ref{th:tame} and $7/2$
of Theorem~\ref{th:conductor} rest on the elementary bound of
Corollary~\ref{cor:third}. They are lowered here. The additional
input is the incidence bound of \cite{Lewko} in prime fields.

\subsection{Pairs of arbitrary cosets}\label{sec:couples}

Keep the notation of \S\ref{sec:polynomial}. Thus $D$ is a group
of order $t$ of units modulo $p^2$ on which reduction is injective,
$h=(p-1)/t$, and $n(A,B)$ counts the solutions of $a+b=1$ in two
unit cosets $A,B$ of $D$.

\begin{thm}\label{th:couples}
For every real $\Delta\ge2$,
\begin{equation}\label{eq:tail}
 \#\{(A,B):n(A,B)\ge \Delta\}\ll t^2/\Delta^3 .
\end{equation}
In particular
\begin{equation}\label{eq:many}
 \sum_{n(A,B)\ge2}n(A,B)^3\ll t^2\log(2t),\qquad
 \sum_{(A,B)\in\mathcal P} n(A,B)\le l+O\big((tl)^{2/3}\big)
\end{equation}
for every set $\mathcal P$ of $l$ ordered pairs of unit cosets.
\end{thm}

The threshold two matters. When $t=1$ there are $p(p-2)$
ordered pairs of unit cosets modulo $p^2$ with one solution.

\begin{proof}[Proof of Theorem~\ref{th:couples}]
For each fibre $F_i$ of $\mathcal C$, put $N_i=|F_i|$ and
let $l_i$ count the nonvertical lines containing at least
$\Delta$ points of the form $(x,f(x))$ with $x\in F_i$. The prime-field incidence
bound~\cite[Theorem 1, (4)]{Lewko} gives, since $N_i\le p$,
\[
         l_i\ll N_i^2/\Delta^3+N_i/\Delta .
\]
For large $\Delta$ absorb the $O(l_i)$ term in $\Delta l_i$; for bounded
$\Delta\ge2$ count pairs of points. Write $C'$ for the implied
absolute constant.

Fix a sufficiently large absolute $C$. For fibres with
$\Delta\le C\sqrt{N_i}$ the first term suffices. Only $N_i\ge2$ can
contribute, so the sum of $l_i$ over these fibres is
$O(t^2/\Delta^3)$ by \eqref{eq:cells}.

For the remaining fibres the second term suffices, and
\[
        l_i\le 2C'N_i/\Delta\le\min(\sqrt{N_i},\Delta).
\]
Two distinct lines meet in at most one point. Thus their
union over the $l_i$ lines covers at least
$\Delta l_i-\binom{l_i}{2}\ge \Delta l_i/2$ points $(x,f(x))$
with $x\in F_i$.
Since the fibres are disjoint, there are at least
$\Delta l/2$ distinct abscissae for $l=\sum l_i$ over these fibres.
There are at most $h^2$ fibres, whence
$l\le\sum_i\sqrt{N_i}\le h\sqrt p$. Also
$l\le\sum_i\binom{N_i}{2}\le t^2$. For $l>0$
Lemma~\ref{lem:poly}(ii) gives
\[
                l\Delta\ll(tl)^{2/3},\qquad l\ll t^2/\Delta^3 .
\]
This proves \eqref{eq:tail}. Sum over dyadic ranges up to $t$
for the first bound of \eqref{eq:many}. For the second bound, list the values $n(A,B)\ge2$ in
nonincreasing order, with one entry for each ordered pair
of cosets $(A,B)$. The $j$th is
$O(t^{2/3}j^{-1/3})$. All other pairs contribute at most one each.
\end{proof}

\subsection{Additive energy of multiplicative subgroups}\label{sec:trace}

Corollary~\ref{cor:third} bounds the energy of a group of
Teichm\"uller units of order $t$ by $O(t^{5/2})$. The exponent is
lowered here. The same argument applies in a prime field.

Let $D$ be a subgroup of order $t$ in $\mathcal R^\times$,
where either $\mathcal R=\Z/p^2\Z$ and reduction on $D$ is
injective, or $\mathcal R=\F_p$ and $t\le\sqrt p$. In both rings
$n(A,B)$ counts solutions of $x+y=1$ in the unit cosets $A,B$.
Put
\[
 r(z)=\#\{(a,b)\in D^2:a-b=z\},\qquad E=\sum_z r(z)^2,
 \qquad E_3=\sum_z r(z)^3.
\]
Write $T_3$ for the number of ordered sextuples in $D$ with equal
sums of three elements on either side. For a set $Q$ of units
write $E(Q,D)$ for the number of solutions of $x-d=x'-d'$ in
$Q\times D\times Q\times D$.

\begin{thm}\label{prop:large}
For $D$ as above,
\begin{equation}\label{eq:energy}
 T_3\ll t^4\log(2t),\qquad
 E\ll t^{551/225}\log(2t)^{53/225}.
\end{equation}
\end{thm}

In $\F_p$ for $t\le\sqrt p$, Murphy, Rudnev, Shkredov and
Shteinikov~\cite[Corollary 6.1]{MRSS} obtain the powers $4$
for $T_3$ and $49/20$ for $E$. The latter drops by $1/900$
in \eqref{eq:energy}. Modulo $p^2$ compare their Lemma~4.4 for
$T_3$ and~\cite[Theorem 24]{SSV} for the full group.

\begin{proof}
Over $\F_p$, $n(A,B)$ is the cardinality of the fibre of
$\mathcal C$ specified by the conditions $x\in A$ and $1-x\in B$,
where $A$ and $B$ are cosets of $\pi D$. If $l$ fibres have
cardinality at least $\Delta\ge2$, then $l\le t^2$ by
\eqref{eq:cells}.
In Lemma~\ref{lem:poly} one has $W=(tl)^{1/3}\le t\le h$ since
$t\le\sqrt p$. Thus $B=1$ in the polynomial construction.
The polynomial involves no $f$, and its derivative conditions
hold throughout each prescribed fibre. Hence
$l\Delta\ll(tl)^{2/3}$, giving \eqref{eq:tail} and \eqref{eq:many}.
For $z\ne0$,
$r(z)=n(z^{-1}D,-z^{-1}D)$, so \eqref{eq:diff} follows as
before. These bounds are now available in both rings.

\emph{The sixth moment.}
Let $E^\times(D-1)$ count ordered solutions of $xy=x'y'$ in
$D-1$, including zero products. The argument of
\cite[Lemma 4.1]{MRSS} gives $T_3\le t^2 E^\times(D-1)$.
Indeed $T_3$ is the sum of squares of the multiplicities of
$h_1-h_2-h_3$. For $h_1,h_2,h_3,a\in D$ put
$\alpha=h_3/(ah_1)$, $\beta=ah_2$. Then
\[
 h_1-h_2-h_3=(a^{-1}-\alpha)(ah_1-\beta)-\alpha\beta.
\]
The four coordinates $\alpha,\beta,a^{-1},ah_1$ run bijectively
over $D^4$. For each difference on the left, its multiplicity
times $t$ is therefore a sum of $t^2$ product multiplicities
on the right. Square, apply Cauchy's inequality in $\alpha,\beta$,
and sum over the difference. For each $\alpha,\beta$ the two
factor sets are unit multiples of $D-1$, as required.

The zero products cost $O(t^2)$. The others give equal ratios
$s=(u-1)/(u'-1)$ with $u,u'\in D\setminus\{1\}$, since every
nonzero difference is a unit. By injectivity, $s\equiv1\bmod p$
forces $s=1$, again costing $O(t^2)$. Otherwise put
\[
 A=(1-s)^{-1}D,\qquad B=-s(1-s)^{-1}D.
\]
The substitution $x=u/(1-s)$, $y=-su'/(1-s)$, excluding
$u=u'=1$, gives multiplicity $n(A,B)-1$ for $s$. Conversely
the fibre of $s\mapsto(A,B)$ has size $n(A,B)$ by taking
$x=1/(1-s)$, $y=1-x$, with inverse $s=-y/x$. Both $s$ and
$1-s$ are units. Thus
\begin{equation}\label{eq:ratiosix}
 E^\times(D-1)\le O(t^2)+\sum_{A,B}n(A,B)(n(A,B)-1)^2 ,
\end{equation}
which is $O(t^2\log(2t))$ by \eqref{eq:many}. This proves
the bound for $T_3$.

\emph{Popular differences.}
For a union of cosets carrying many differences,
\eqref{eq:ratiosix} controls the overlap with multiplicative
translates. Put
\[
 H_0=\sum_x r(x)^{3/2},\qquad L=\log(2t),
 \qquad G=\mathcal R^\times/D.
\]
Let $r_a$ be the value of $r$ on the coset $a\in G$. Since
every nonzero difference is a unit,
\[
 \sum_{a\in G}r_a=t-1,
 \qquad
 \sum_{a\in G}r_a^{3/2}\le H_0/t.
\]

Let $\Delta\ge1$, and let $Z$ be a union of unit cosets on which
$r\ge \Delta$. Write $S=Z/D$, $n=|S|$, and $z=tn$. For $b\in G$
set
\[
 C_S(b)=|\{i\in S:ib\in S\}|,
 \qquad
 c_r(b)=\sum_{a\in G}r_a r_{ab}.
\]
Then
\[
 \sum_b C_S(b)=n^2,\qquad C_S(b)\le n,
 \qquad \Delta^2C_S(b)\le c_r(b).
\]
Dividing a difference by its second entry gives
$r_a=|(D-1)\cap a|$. Thus $c_r(b)$ counts ordered pairs in
$(D-1)\setminus\{0\}$ whose ratio lies in $b$. Cauchy's
inequality within each coset gives
\[
 \sum_b c_r(b)^2\le t\,E^\times(D-1)\ll t^3L.
\]
Consequently,
\[
 \sum_b C_S(b)^2\ll
 \min\!\left(n^3,\frac{t^3L}{\Delta^4}\right),
 \qquad
 \sum_b C_S(b)^{3/2}
 \ll n\min\!\left(n^{3/2},\frac{t^{3/2}L^{1/2}}{\Delta^2}\right).
\]
The second estimate uses Cauchy's inequality and $\sum_b C_S(b)=n^2$.

For $i,j\in G$, define
\[
 g(i,j)=\sum_{a\in G}r_a\,\ind_S(ai)\ind_S(-aj).
\]
In $E(Z,D)=\sum_{u,v\in Z}r(u-v)$ the diagonal contributes
$tz$. Fix $u-v$ in the coset $a$. If $u/(u-v)$ and $-v/(u-v)$
lie in $i,j$, respectively, there are $n(i,j)$ choices and
membership in $Z$ requires $ai,-aj\in S$. Each coset contains
$t$ possible differences. Hence
\[
 E(Z,D)=tz+t\sum_{i,j\in G}n(i,j)g(i,j).
\]
As $\sum_{i,j}g(i,j)=(t-1)n^2$, the diagonal and the terms
of weight at most one cost $O(z^2)$. By \eqref{eq:many},
\[
 \sum_{i,j}(n(i,j)-1)_+^3\ll t^2L.
\]
For fixed $i,j$, at most $C_S(-j/i)$ terms in $g(i,j)$ are
nonzero. Thus H\"older's inequality and a change of variables give
\[
\begin{aligned}
 \sum_{i,j}g(i,j)^{3/2}
 &\le
 \sum_{i,j}C_S(-j/i)^{1/2}
       \sum_a r_a^{3/2}\ind_S(ai)\ind_S(-aj)\\
 &=
 \left(\sum_a r_a^{3/2}\right)\sum_b C_S(b)^{3/2}\\
 &\ll \frac{H_0}{t}\,
       n\min\!\left(n^{3/2},
                    \frac{t^{3/2}L^{1/2}}{\Delta^2}\right).
\end{aligned}
\]
Applying H\"older with exponents $3$ and $3/2$ to the sum
weighted by $(n(i,j)-1)_+$ gives
\begin{equation}
 E(Z,D)\ll z^2+
 tH_0^{2/3}L^{1/3}n^{2/3}
 \min\!\left(n,\frac{tL^{1/3}}{\Delta^{4/3}}\right).
 \label{eq:overlap}
\end{equation}

\emph{The trace inequality.}
The trace method of~\cite[\S5.3 and Remark 5.1]{MRSS}
and~\cite[Lemma~21 and (57)--(58)]{SSV} applies to any even
real $D$-invariant function $w$ on the additive ring. Put
$S_w=\sum_x w(x)r(x)$ and, for $a,b\in D$, set
$M_{ab}=w(a-b)$ and $M'_{ab}=r(a-b)$. Then
\begin{equation}\label{eq:weighted-trace}
 E^2 S_w^4\le t^6 E_3\sum_{x,y}w(x)^2 w(y)^2 r(x-y)^2.
\end{equation}
Indeed, $M'$ is a Gram matrix of translates of $\ind_D$ and is
positive semidefinite. The constant vector is an eigenvector of
$M$ and $M'$ with respective eigenvalues $S_w/t$ and $E/t$, so
$\operatorname{tr}(M^2 M')\ge S_w^2 E/t^3$. Write the trace as
$\sum_{x,y} C(x,y)w(x)w(y)r(x-y)$, where $C(x,y)$ counts triples
in $D^3$ with differences $a-b=x$, $a-c=y$. Two triples
with the same differences differ by a common translation $h$;
thus $\sum C(x,y)^2=\sum_h r(h)^3=E_3$. Cauchy's inequality gives
\eqref{eq:weighted-trace}. In particular $w=\sqrt r$ gives
\begin{equation}\label{eq:trace}
 H_0^4 E^2\le t^6 E_3\Sigma,\qquad
                   \Sigma=\sum_{x,y}r(x)r(y)r(x-y)^2.
\end{equation}

\emph{Estimating $\Sigma$.}
The terms with $x=y$ contribute $t^2E$. Those with
$x\ne y$ and $r(x-y)\le\sqrt t$ contribute at most
$\sqrt t\,T_3$, since
\[
 \sum_{x,y}r(x)r(y)r(x-y)=T_3.
\]
For $\Delta=2^j\sqrt t$, $j\ge0$, let
\[
 Z=\{d\ne0:\Delta<r(d)\le2\Delta\}.
\]
This is a union of $n\ll t^2/\Delta^3$ unit cosets by \eqref{eq:diff}.

Using additive convolution, write $r=\ind_D*\ind_{-D}$. Cauchy's inequality gives
\[
\begin{aligned}
 \sum_{x-y\in Z}r(x)r(y)
 &=\langle \ind_Z*r,r\rangle\\
 &\le \|\ind_Z*\ind_D\|_2\,\|\ind_D*r\|_2\\
 &=\sqrt{E(Z,D)T_3}.
\end{aligned}
\]
Indeed $\|\ind_D*r\|_2^2=T_3$ by transposition.
This class contributes at most $4\Delta^2\sqrt{E(Z,D)T_3}$ to
$\Sigma$. By \eqref{eq:overlap}, $T_3\ll t^4L$ and
$n\ll t^2/\Delta^3$, the contribution is
\[
 \ll
 \frac{t^5L^{1/2}}{\Delta}
 +H_0^{1/3}
  \min\!\left(
    t^{25/6}L^{2/3}\Delta^{-1/2},
    t^{11/3}L^{5/6}\Delta^{1/3}
  \right).
\]
Sum the first term geometrically. The terms in the minimum
coincide at $\Delta_0=t^{3/5}L^{-1/5}$. Sum the increasing one below
$\Delta_0$ and the decreasing one above it. This gives
\[
 \Sigma\ll
 t^2E+\sqrt t\,T_3
 +t^{9/2}L^{1/2}
 +t^{58/15}H_0^{1/3}L^{23/30}.
\]
Since $E\ll t^{5/2}$, $T_3\ll t^4L$ and $H_0\ge t^2$, the
last term dominates, with $t^{1/30}$ to absorb $L^{7/30}$.
Using $E_3\ll t^3L$ in \eqref{eq:trace} gives
\[
 E^2H_0^{11/3}\ll t^{193/15}L^{53/30}.
\]
Take $V=t^2H_0^{-2/3}$. For $r\le V$ bound $r^2$ by
$V^{1/2}r^{3/2}$. Above $V$ sum \eqref{eq:diff} on dyadic blocks
and add $t^2$ for the diagonal. Thus
\[
 E\ll V^{1/2}H_0+t^3/V+t^2\ll tH_0^{2/3}.
\]
Here $t^2=\sum r\le H_0\le t^{5/2}$, so $V\ge1$.
Substituting $H_0\gg(E/t)^{3/2}$ gives
$E^{15/2}\ll t^{551/30}L^{53/30}$, or
\[
 E\ll t^{551/225}L^{53/225}.\qedhere
\]
\end{proof}

\subsection{The trace inequality modulo a prime power}\label{sec:localize}

The square conductor calls for a bound in terms of $t$.
At mixed conductors a bound uniform in $t$ will suffice.
In the rest of this appendix $X\lesssim Y$ means
$X\ll Y\log(2t)^C$ with absolute constants.

\begin{thm}\label{th:localenergy}
Let $D$ have order $t$. If $D\subseteq\F_p^\times$ and
$t\le\sqrt p$, then $E\lesssim t^{93/38}$. If
$D\subseteq(\Z/p^2\Z)^\times$ and reduction on $D$ is injective,
then
\[
 E\lesssim t^{93/38}\quad(t\le p^{19/32}),\qquad
 E\lesssim (pt^{43})^{1/18}\quad(t\ge\sqrt p).
\]
In particular $E\lesssim p^{22/9}$ modulo $p^2$ for every such $D$.
\end{thm}
The first exponent saves $1/380$ over $49/20$. For the full group
of Teichm\"uller representatives the second saves $2/117$ over
the power $32/13$ in~\cite[Theorem 24]{SSV}. In the intermediate
range the bound of Theorem~\ref{prop:large} will be useful.

\begin{proof}
Let $\pi$ denote reduction to $\F_p$, or the identity in the
field case. Suppose $E>2t^2$, the other case being immediate.
Sort nonzero differences dyadically, first by multiplicity
$V\le r<2V$, then within each class by the fibre size under
$\pi$. The $O(\log^2(2t))$ sets are symmetric unions of
$D$-cosets. As the diagonal costs $t^2<E/2$, some set $Y$,
with $b=|Y|/t$, satisfies
\begin{equation}\label{eq:V}
        tbV^2\le E\lesssim tbV^2,\qquad V\lesssim t^3/E .
\end{equation}
Indeed $tbV^3\le E_3\ll t^3\log(2t)$ gives the second bound.

Apply \eqref{eq:weighted-trace} with $w=\sqrt V\ind_Y$.
By \eqref{eq:V}, $S_w\gtrsim E/\sqrt V$; using
$E_3\lesssim t^3$ gives
\begin{equation}\label{eq:traceY}
 \frac{E^6}{t^9V^2}\lesssim
             \Sigma_Y:=V^2\sum_{x,y\in Y}r(x-y)^2 .
\end{equation}
Here the diagonal costs at most $t^2E$, and the terms with
$r(x-y)<\Delta_0$ cost at most $\Delta_0 T_3$ since $V\le r$ on $Y$.
For $\Delta=2^j\Delta_0$, $j\ge0$, let $Z$ be all nonzero differences
with $\Delta\le r<2\Delta$, or a union of cosets among them.
Put $n=|Z|/t$. Then
\begin{equation}\label{eq:tripledef}
 n\ll t^2/\Delta^3,\qquad
 N(Y,Z)=\#\{(x,y,z)\in Y^2\times Z:x-y=z\}.
\end{equation}
The cost of $Z$ is at most $4\Delta^2V^2 N(Y,Z)$.

Both estimates for $N(Y,Z)$ use the prime-field incidence bound
\begin{equation}\label{eq:ST}
 I(\mathcal P,\mathcal L)\ll
    (|\mathcal P||\mathcal L|)^{2/3}
   +|\mathcal P|+|\mathcal L|+|\mathcal P||\mathcal L|/p
\end{equation}
for sets of points and affine lines
\cite[Theorem 1, (4)]{Lewko}.
One counts the second digit, the other counts reductions
of factorizations.

\medskip\noindent\emph{The second digit.}

Take $\mathcal R=\Z/p^2\Z$ and $t\ge\sqrt p$.
Put $G_0=\F_p^\times/\pi D$ and $h=|G_0|$.
The coset of $(1+pa)v^p$ has two labels, the class of $v$
in $G_0$ and its digit $a\in\F_p$. Above $\sigma\in G_0$ let
$A_\sigma,B_\sigma$ be the digit sets of $Y,Z$ of respective
sizes $b_\sigma,n_\sigma$. Then
\begin{equation}\label{eq:digit}
 N(Y,Z)\ll t\bigl((ht^2)^{1/3}(nb^2)^{2/3}+pn+nb^2\bigr).
\end{equation}

Normalize $x-y=z$ by $z$ and put $u=\pi(x/z)$. Then
$1-u=\pi(-y/z)$. For $i,j\in G_0$, put
$C_{ij}=\{u\in i:1-u\in j\}$. If $z$ has labels $(\sigma,s)$
and $x,y$ have digits $a,a'$, then \eqref{eq:carry} gives
\[
                f(u)+s=au+a'(1-u).
\]
Negation leaves the digit unchanged. For fixed $\sigma,i,j$
take the points and lines
\[
 (u,f(u)+s),\quad u\in C_{ij},\ s\in B_\sigma,\qquad
 v=au+a'(1-u),\quad a\in A_{\sigma i},\ a'\in A_{-\sigma j}.
\]
The slope and intercept recover $a,a'$. Each incidence gives
exactly $t$ triples. There are $t$ choices for $z$ with labels
$(\sigma,s)$. Its reduction and $u$ determine the reductions of
$x,y$, and the digits fix the lifts.

For $N_{ij}=|C_{ij}|$ one has $\sum N_{ij}^2\le p+t^2\le 2t^2$
by \eqref{eq:cells}. The sum of the first terms of \eqref{eq:ST}
is bounded by
\[
 \sum_{\sigma,i,j}(N_{ij} n_\sigma b_{\sigma i} b_{-\sigma j})^{2/3}
 \le \left(h\sum_{i,j}N_{ij}^2\right)^{1/3}(nb^2)^{2/3}
\]
by H\"older. There are at most $pn$ points summed over the
indices. Each of the at most $n$ active $\sigma$ gives at most
$b^2$ lines summed over $i,j$. The density term costs at most
$nb^2$ since $N_{ij}\le p$. This proves \eqref{eq:digit}.

Take $\Delta_0=\max(\sqrt t,V\sqrt{p/t})$. In \eqref{eq:digit} use
$h\le p/t$, $n\ll t^2/\Delta^3$ and $b\le E/(tV^2)$. The contribution
of $Z$ is
\[
 \ll p^{1/3}t^{4/3}E^{4/3}V^{-2/3}
       + t^3pV^2/\Delta + tE^2/(\Delta V^2).
\]
The middle term is at most $p^{1/2}t^{7/2}V$. Add the dyadic
ranges and $t^2E+\Delta_0T_3$, and multiply by $t^9V^2/E^6$.
Using \eqref{eq:traceY}, \eqref{eq:V} and $E\ll t^{5/2}$ gives
\[
 1\lesssim \frac{t^{39/2}}{E^8}
       +\frac{(pt^{43})^{1/2}}{E^9}
       +\frac{(pt^{43})^{1/3}}{E^6}
       +\frac{t^{19/2}}{E^4}.
\]
As $p\ge t$, this gives $E\lesssim(pt^{43})^{1/18}$.
For $t<\sqrt p$ already $E\ll p^{5/4}$ by \eqref{eq:diff}.
Hence $E\lesssim p^{22/9}$ throughout the ring case.

\medskip\noindent\emph{Multiplicative translates.}
For the exponent $93/38$, both ranges give $p\ge t^{32/19}$.
To control collisions under reduction, let $X$ consist of nonzero
differences in $\pi D$ of multiplicity at least $W\ge\sqrt t$.
Apply \eqref{eq:ST} to the points $(\pi D)^2$ and lines $y=ax-u$
for $a\in\pi D$, $u\in X$. Each representation gives $t$
incidences, so
\[
 Wt|X|\ll (t^3|X|)^{2/3}+t^2+t|X|+t^3|X|/p .
\]
For large $t$ absorb the last two terms on the left since
$t^2/p\le t^{6/19}$. The first two give
$|X|\ll t^3/W^3+t/W\ll t^3/W^3$ since $W\le t$ for nonempty
$X$. Bounded $t$ is immediate. Suppose the nonempty reduction
fibres of $Z$ have size in $[m,2m)$. By injectivity on $D$ each
point of $\pi Z$ then has multiplicity at least $m\Delta$ as a
difference in $\pi D$. Since $|\pi Z|\ge tn/(2m)$,
\begin{equation}\label{eq:fibredZ}
              n\ll t^2/(\Delta^3m^2) \qquad(\Delta\ge\sqrt t).
\end{equation}

Set
\[
 e_0=93/38,\qquad \Delta_0=t^{11/19},\qquad \theta=t^{-1/19}.
\]
Suppose $E\ge t^{e_0}$. In \eqref{eq:traceY} the diagonal
and small multiplicities contribute $\lesssim t^{8e_0-15}$
since $4+11/19=8e_0-15$. For each $\Delta\ge \Delta_0$ group $Z$ by
its reduction fibre size as in \eqref{eq:fibredZ}. Write
$[l,2l)$ for the corresponding range on $Y$. These partitions
cost only logarithms.

Put $A=Y/D$, $S=Z/D$ in $G=\mathcal R^\times/D$, and
\[
 C(\lambda)=|\{i\in A:i\lambda\in A\}|,\qquad T=t^3/V^4.
\]
Then $\sum_\lambda C(\lambda)^2\lesssim T$ since $V^2 C(\lambda)\le c_r(\lambda)$.
Also $b^2\le E^2/(t^2 V^4)\ll T$. For dyadic $1\le k\le b$
let
\[
 P_k=\{\lambda:k\le C(\lambda)<2k\},\qquad \Lambda=T/k^2 .
\]
Then $\Lambda\gg1$ and $|P_k|\lesssim\Lambda$. Call $s\in S$ rich at
scale $k$ if at least $\theta\Lambda$ elements $s'\in S$ satisfy
$s/s'\in P_k$. Let $S_0$ consist of those rich at no scale.
For $S_0$ division by $z$ gives a small second moment.
The other $z$ have many factorizations at some scale.

Let $N_0$ count triples in \eqref{eq:tripledef} with $zD\in S_0$.
Then $N_0=t\sum_{i,j}n(i,j)g(i,j)$, where
\[
               g(i,j)=\sum_{s\in S_0}\ind_A(si)\ind_A(-sj).
\]
As $n(i,j)$ counts solutions with sum one, the same
normalization as in \eqref{eq:overlap} applies. Here
\[
 \sum g\le nb^2,\qquad
 \sum g^2=\sum_{s,s'\in S_0} C(s/s')^2\lesssim\theta nT .
\]
Indeed each $s$ contributes at most $4k^2\theta\Lambda$ at scale
$k$. By \eqref{eq:many}, H\"older and
$\sum g^{3/2}\le (\sum g\sum g^2)^{1/2}$,
$N_0\lesssim tnb^2+t^{5/3}(nb^2\cdot\theta nT)^{1/3}$.
Consequently
\begin{equation}\label{eq:notrich}
   \Delta^2V^2N_0\lesssim \frac{tE^2}{\Delta V^2}
               +\theta^{1/3}t^4\left(\frac{E}{tV}\right)^{2/3}.
\end{equation}

Fix $k$, let $N_k$ count the triples with $zD$ rich at $k$
and let $P$ be the preimage of $P_k$ in $\mathcal R^\times$.
Each such $z$ has at least $\theta\Lambda t$ factorizations $z=\lambda w$,
$\lambda\in P$, $w\in Z$. At least $\theta\Lambda t/(2m)$ pairs remain
distinct after reduction, since a projected $w$ has fewer than
$2m$ lifts and each fixes $\lambda$. For each projected triple counted
here choose one lift with $zD$ rich at $k$. Its factorizations
give incidences of points
$(\pi w,\pi y)$ in $\pi Z\times\pi Y$ with lines $y=x_0-\lambda_0w$,
$\lambda_0\in\pi P$, $x_0\in\pi Y$. Each incidence recovers the
projected triple and factorization. The triple has at most
$4l\min(l,m)$ lifts, since two entries determine the third.

Put $P_1=(tn/m)(tb/l)$ and $L_1=t\Lambda(tb/l)$. There are at most
$P_1$ points and, up to logarithms, at most $L_1$ lines.
Thus \eqref{eq:ST} gives
\[
 N_k\lesssim \frac{l\min(l,m)m}{\theta\Lambda t}
 \bigl((P_1 L_1)^{2/3}+P_1+L_1+P_1L_1/p\bigr).
\]
For the first term use $\Lambda\ge T/b^2$ and \eqref{eq:fibredZ}.
The fibre factor $m^{1/3}\min(l,m)l^{-1/3}$ is at most
$m^{4/3}$ and cancels against the saving in $n^{2/3}$.
For the linear terms use $nm^2\ll t^2/\Delta^3$, $n\ge1$ and
$\Lambda\gg1$. For the density term use $\min(l,m)\le l$. Multiplying by
$\Delta^2V^2$, the first term is at most
$\theta^{-1}\Delta^2V^2 t^{5/3} b^2(t^2/\Delta^3)^{2/3} T^{-1/3}$
up to logarithms. Substituting for $T$ and $b$ gives
\begin{equation}\label{eq:isrich}
 \Delta^2V^2N_k\lesssim \theta^{-1}
     \left(\frac{E^2}{V^{2/3}}+\frac{t^2 E}{\Delta}
                         +\frac{t^3 E^2}{\Delta V^2 p}\right).
\end{equation}

To finish, multiply \eqref{eq:notrich} and \eqref{eq:isrich}
by $t^9 V^2/E^6$. The resulting terms are
\[
 \frac{t^{10}}{\Delta E^4},\quad
 \frac{\theta^{1/3}t^{37/3}V^{4/3}}{E^{16/3}},\quad
 \frac{t^9V^{4/3}}{\theta E^4},\quad
 \frac{t^{11} V^2}{\theta \Delta E^5},\quad
 \frac{t^{12}}{\theta \Delta pE^4}.
\]
Upon extracting $E^{-4}$ and using $V\lesssim t^3/E$,
$E\ge t^{e_0}$, $\Delta\ge \Delta_0$ and $p\ge t^{32/19}$, the powers of
$t$ are at most
$179/19,186/19,186/19,347/38,186/19$, respectively.
Each is at most $4e_0$. The small terms give
$\lesssim(t^{e_0}/E)^8$. Summing over dyadic $\Delta,m,k$ costs only
logarithms, even if a coset is rich at several scales.
Thus \eqref{eq:traceY} gives $E\lesssim t^{e_0}$.
\end{proof}

\subsection{The tame exponents}\label{sec:tame-sharp}

\begin{thm}\label{th:tame-sharp}
In Theorem~\ref{th:tame} the lower bounds on $s$ at $q=p^2$ and
$q=p^3$ may be replaced by $p^{55/131+\eta}$ and
$p^{101/776+\eta}$. In Theorem~\ref{th:ranks} the bounds over
$F_2$ and $F_\infty$ may be replaced by $p^{186/131+\epsilon}$
and $p^{1653/776+\epsilon}$.
\end{thm}

\begin{proof}
Take $c$, $R$ and $t$ as in the proof of Theorem~\ref{th:tame}.
At $n=2$,
$t\ll_g p^{76/131-\eta}$, so $t\le p^{19/32}$ for large $p$.
Theorem~\ref{th:localenergy} gives $R\mathscr E\lesssim t^{131/38}$.
At $n=3$, $t\ll_g p^{675/776-\eta}$ and
Theorem~\ref{prop:large} gives $R\mathscr E\lesssim t^{776/225}$.
Since
\[
    \frac{76}{131}\cdot\frac{131}{38}=2,\qquad
    \frac{675}{776}\cdot\frac{776}{225}=3,
\]
the margin $\eta$ absorbs both the logarithms and the fixed
factor $Nm^2$ in \eqref{eq:criterion}. The rank bounds follow
from the proof of Theorem~\ref{th:ranks} with $\alpha_2=55/131$
and $\alpha_3=101/776$.
\end{proof}

\subsection{The conductor exponent}\label{sec:graph}

By Theorem~\ref{th:localenergy} the exponent $\rho=5/9$ is
admissible in \S\ref{sec:mix}. For instance
Theorem~\ref{th:move} at $n=4$ then allows $D\le p^{5/18-\eta}$.
Improving the exponent $7/2$ of Theorem~\ref{th:conductor}
to $66/19$ in Theorem~\ref{th:conductor-sharp} requires a
further argument.

The proof of Theorem~\ref{th:mix} ends with two counts under a
square root. Both counts come from the same quadruples. Keeping all the
congruences in the first saves a factor when the image in the
principal units is large. A small image instead permits completion
of a second moment on a short interval.

\begin{lemma}\label{lem:graph}
Let $T$ be odd and squarefree, $(C,T)=1$, $H\le G_T$ of
index $h$, and $f:H\to G_C$ a homomorphism taking values
congruent to $1$ at every odd prime dividing $C$ and modulo
$(4,C)$. Put
\[
           J=|f(H)|,\qquad L=\prod_{p^k\parallel J}p^{\lceil k/2\rceil}.
\]
The additive energy of $\{(x,f(x)):x\in H\}$ in
$\Z/T\Z\times\Z/C\Z$ is at most $d_2(T)T^3/L$.
\end{lemma}

\begin{proof}
The principal unit groups are cyclic of coprime orders. Thus
$f(H)$ is cyclic, the product of its local images. A nontrivial
image of order $p^k$ at $p^n\parallel C$ is
$1+p^{n-k}\Z/p^n\Z$. Reduce there to
$p^{n-k+\lceil k/2\rceil}$ and omit trivial factors. This gives
a quotient $P$ of order $L$ and a map $f_0:H\to P$. Retain
only the additive condition in this quotient.

On $P^3$ consider $F(a,b,c)=\ind_{a+b=c+1}$, the equality
being taken in the reduced residue ring. For $z\mid L$ let
$X_z$ be the subgroup of order $z$ in $\widehat P$. Then
\begin{equation}\label{eq:digitmass}
 \sum_{\alpha,\beta,\gamma\in X_z}
             |\widehat F(\alpha,\beta,\gamma)|
             \le\frac{z^2}{L\operatorname{rad}(z)}.
\end{equation}
The quotient $P_z$ dual to $X_z$ retains order $p^s$, $s=v_p(z)$,
at each factor, with elements $1+p^{n-k}u$ modulo $p^{n-k+s}$.
Both $P$ and $P_z$ are full additive cosets. Given $a,b$, the
element $c=a+b-1$ belongs to the coset and is unique. The
conditional mean of $F$ on $P_z^3$ is therefore $z/L$ times
the corresponding indicator. Its mean square is $z/L^2$.

For $s>0$ the order-$p$ subgroup acts by translations.
Multiplication by $1+p^{n-k+s-1}v$ adds $p^{n-k+s-1}v$
since $n-k\ge1$. The indicator is unchanged by translating
the first and third entries together, or the second and third.
For a nonzero Fourier coefficient the restrictions of
$\alpha,\beta$ to this subgroup are therefore both inverse to
that of $\gamma$. This leaves at most $z^3/\operatorname{rad}(z)^2$
triples. Parseval and Cauchy's inequality give \eqref{eq:digitmass}.

Divide a quadruple by its fourth element in both coordinates.
This costs $|H|$ and leaves $x+y=w+1$ in $H$ with weight
$F(f_0(x),f_0(y),f_0(w))$. Expand $F$. Extend each pullback
by zero off $H$ by averaging its $h$ extensions to $G_T$.
If the three conductors have least common multiple $m\mid T$,
the sum over $x+y=w+1$ in $G_T$ costs at most $T^2/m$.
Indeed at $\ell\mid m$ a nontrivial character kills the zero
frequency in additive orthogonality. At nonzero frequencies
the three Gauss sums each cost at most $\sqrt\ell$ and depend
on the frequency through a character. The remaining sum has
unit additive frequency, so costs at most $\sqrt\ell$. Division
by $\ell$ gives $\ell$. Elsewhere use $\ell^2$.

The characters of $P$ whose pullbacks admit extensions through
$G_m$ form a subgroup of order $z=z_m$. The key inequality is
\begin{equation}\label{eq:digitorder}
                z^2\le h\operatorname{rad}(z)\varphi(m).
\end{equation}
Let $\omega$ be an extension through $G_m$ for a generator of
this subgroup. Its restriction to $H$ has order $z$ and is an
$N$th power there for $N=J/L$, by cyclicity of $f(H)$. Extend
a root to a character $\nu$ of $G_T$. Then
$\omega^h=\nu^{hN}$, since $\omega\nu^{-N}$ is trivial on $H$.
Fix $p^s\parallel z$, $k=v_p(J)$ and $b=v_p(h)$. If $b\ge s$,
then $v_p(\varphi(m))\ge s$ already suffices. If $b<s$, restrict
the last identity to the direct factor $G_m$. The order of
$\omega^h$ there is divisible by $p^{s-b}$. The restriction of
$\nu$ therefore has order divisible by $p^{s+\lfloor k/2\rfloor}$.
Here $s\le\lceil k/2\rceil$, so this exponent is at least $2s-1$.
This proves \eqref{eq:digitorder}.

For each $m$ the extension weights over any one triple have
mass at most one. Since $|H|\le T/h$, \eqref{eq:digitmass}
and \eqref{eq:digitorder} bound the energy by
\[
 \frac Th\sum_{m\mid T}\frac{T^2}{m}
             \frac{z_m^2}{L\operatorname{rad}(z_m)}
            \le \frac{d_2(T)T^3}L .\qedhere
\]
\end{proof}

\begin{prop}\label{pr:choice}
Use the notation of Theorem~\ref{th:mix}, with $a$ bounded,
and write $D=\operatorname{rad}(q)$. Put
$\mathcal K(x)=\sum_{u\in U}\beta(u)\operatorname{Kl}_q(xu)$
on units, extending by zero elsewhere. At least one of the
following bounds holds, with constants depending on the bound for $a$.
\begin{align}
  \frac1q\sum_{x\bmod q}|\mathcal K(x)|^4
      &\ll q^{o(1)}D^{5/2-1/38},\label{eq:graphfour}\\
  \sum_{j\le J_0}|\mathcal K(b'j)|^2
      &\ll q^{o(1)}D^{1+9/19}(J_0+D^2)
      \qquad (J_0\ge1,\ b'\in G_q).\label{eq:graphsecond}
\end{align}
In the second alternative the estimate is simultaneous for all
the indicated intervals and scalings. Each factor $q^{o(1)}$
is uniform in $U$ and $\beta$ for bounded $a$.
\end{prop}

\begin{proof}
First suppose $Q$ is odd or divisible by $2^8$. In
\eqref{eq:mixsum} fixing the square class and, if necessary,
$w\bmod8$ gives translates of one subgroup. Thus $\mathcal L,M,T$
are the same on every nonempty part. Put
\[
 r=t/T,\qquad C=Q/(MT),\qquad C'=C/(2,C),\qquad
 L_0=\#\{w_d\bmod C\}.
\]
The primes of $T$ are exactly the odd primes of exponent one
in $Q/M$. Thus $(C,T)=1$, although $T\mid M$. The labels
modulo $Q/M$ form a coset of a fixed subgroup. Hence $L_0$ too
is independent of the part. The parts cost $q^{o(1)}$ in either
moment. The fourth moment saves $L_0^{1/18}$ and the second
costs $L_0$. At $L_0=D^{9/19}$ one has
$D^{7/2}L_0^{-1/18}=D^3L_0=D^{66/19}$.

\emph{The fourth moment.}
For $y\in G_M$ average over all lifts $v=y+Ml$, this time
including the dyadic component of $l$ in the Fourier variable.
In $e_{Q/M}(2l w_d)$ the frequency is $w_d$ up to a common unit
modulo $TC'=Q/(Q,2M)$. Thus the argument after
\eqref{eq:fibres} applies to
\[
                        Y=\{w_d\bmod TC'\}.
\]
It still injects modulo $t$. The second count under the square
root there is at most $q^{o(1)}T^2r^{3-\rho}$ by dropping its
dyadic congruence. For the first count the bound is
\begin{equation}\label{eq:graphone}
            E_{TC'}(Y)\ll q^{o(1)} T^3 r^{3-\rho} Z^\rho/L,
\end{equation}
with $Z,L$ defined below.

Multiply by a unit to make $Y$ a subgroup. The kernel of the
projection to $G_r$ injects into $G_T$ by injectivity modulo
$t$. Its projection to $G_{C'}$ consists of principal units,
also at $2$ since $w\bmod8$ was fixed. Thus it is a graph
as in Lemma~\ref{lem:graph}. Write $J$ for the order of its
image in $G_{C'}$ and take $L$ as in that lemma. There are at
most $r$ fibres over $G_r$, and passage from $C$ to $C'$ loses
at most a factor two. Hence $L_0\le 2rJ$.

On this kernel $w\equiv1\bmod C'/J$. Let $P$ be the odd part
of $C'/J$. Then $\operatorname{rad}(P)=r$. The projections of
$Y$ to $G_r$ and $G_P$ have the same kernel, so the image
modulo $P$ labels the fibres bijectively and injects modulo $r$.
Let $Z$ be the product of the primes occurring just once in $P$.
Each had exponent at least two in $C'$, hence divides $J$, so
$Z\mid L$. By Lemma~\ref{lem:labels} there are at most
$q^{o(1)}r^{3-\rho}Z^\rho$ additive quadruples of labels.

For each such quadruple let $F_i$ be the four fibres in $Y$.
By orthogonality and H\"older's inequality on the additive
characters modulo $TC'$,
\[
 \#\{y_i\in F_i:y_1+y_2=y_3+y_4\}
 \le\prod_{i=1}^4 E_{TC'}(F_i)^{1/4}
 = E_{TC'}(F_1) \le d_2(T)T^3/L.
\]
Indeed, all fibres are unit multiples of the same graph.
This proves \eqref{eq:graphone}.

Take $\rho=5/9$. The square root of the product of the two
bounds, multiplied by $q^{o(1)}B^{5/2}$ as in \eqref{eq:fibres},
bounds the normalized fourth moment by
\[
 q^{o(1)}(Bt)^{5/2}r^{-1/18}(Z^\rho/L)^{1/2}
 \le q^{o(1)}D^{5/2}r^{-1/18}J^{-1/9}
 \ll q^{o(1)}D^{5/2} L_0^{-1/18}.
\]
The inequalities use $Z\le L$, $L\ge\sqrt J$ and $L_0\le 2rJ$. Hence
\eqref{eq:graphfour} holds if $L_0\ge D^{9/19}$.

\emph{An interval.}
The complementary estimate is
\begin{equation}\label{eq:graphshort}
     \sum_{j\le J_0}|\mathcal K(b'j)|^2
                  \ll q^{o(1)}L_0 (J_0+BMT)Bt .
\end{equation}
Within a square class $x$ and $v^2$ in \eqref{eq:mixsum}
are fixed unit multiples of $j$ modulo $B$ and $Q$, respectively.
For an upper bound sum over all roots $v$. Group labels by
$w_d\bmod C$ and apply Cauchy's inequality to the $L_0$ groups.
In each group fix a representative $w_*$ and remove the common
phase $e_Q(2vw_*)$. This leaves
\[
   \sum_{d\ {\rm in\ the\ group}}
       e_{MT}\bigl(2v(w_d-w_*)/C\bigr) F_d(x,v\bmod M).
\]
The integer quotient is well defined modulo $MT$ without
any condition on $(C,M)$. Given $x\bmod B$ and $v\bmod MT$,
$j$ is determined modulo $BMT$. This leaves at most
$1+J_0/(BMT)$ choices of $j$ and $O(2^{\omega(q)})$ roots
modulo $Q$ for each. By positivity extend to all $x\in G_B$
and $v\bmod MT$.

For fixed $y=v\bmod M$ average over the $T$ lifts. Equal
frequencies require $w_d\equiv w_{d'}\bmod T$ since $(2C,T)=1$.
They already agree modulo $C$, so $d=d'$. Only squares remain,
each of mean at most $2eB$ over $x,y$ by \eqref{eq:Fsup}.
There are at most $t$ labels. Restoring the completion cost
and $L_0$ gives \eqref{eq:graphshort}. Since $M\le2aB$ and
$T\le t$, one has $BMT\ll D^2$. This gives
\eqref{eq:graphsecond} for $L_0<D^{9/19}$.

For $1\le v_2(q)\le7$ partition by the dyadic coordinate as
in Theorem~\ref{th:mix}. Each part uses the same odd kernel up
to a unit scaling and a bounded dyadic factor. Bound this factor
and extend to all $j\le J_0$ or all dyadic arguments.
Uniformity in the scaling preserves the alternative.
\end{proof}

\begin{thm}\label{th:conductor-sharp}
Fix $\eta>0$. For $q$ sufficiently large in terms of $g,\eta$,
one has $L(g,\xi,m)\ne0$ if
$q\ge\operatorname{rad}(q)^{66/19+\eta}$. In
Theorem~\ref{th:several} the bounds for $\rk A(V)$ and for the
analytic ranks over number fields contained in $V$ hold with
$D^{66/19+\epsilon}$.
\end{thm}

\begin{proof}
Keep the notation of the cusp calculation in \S\ref{sec:conclude},
with $c$ bounded in terms of $g$. Thus $Q$, $U'$, $\zeta$ and $L_0$
are as in Lemma~\ref{lem:cusp}. This use of $L_0$ differs from that
in the proof of Proposition~\ref{pr:choice}.
Assume $q\ge(q_1q_2)^{z+\eta}$ with $z=66/19$. Write
$D'=\operatorname{rad}(Q)$. For large $q$,
$Q\ge (D')^{z+\eta/2}$, since otherwise
$(D')^{z+\eta}\le q\le N(D')^{z+\eta/2}$ would bound $D'$ and
then $q$. Put
\[
         \nu=\frac1{10}\left(1-\frac z{z+\eta/2}\right),
          \qquad \delta=\nu/2 .
\]
Then $R\le cD'$ and $(D')^z\le Q^{1-10\nu}$.
Use Proposition~\ref{pr:choice} for the actual subgroup $U'$
at the cusp, with character $\zeta|_{U'}$. Its intersection
with $W$ at modulus $Q$ has size at most $c$.

In the first alternative take $\mathscr B=\max(R^2,(D')^{z-1})$
since $5/2-1/38=z-1$. Then $R\mathscr B\ll_g (D')^z$.
Lemma~\ref{lem:cusp} gives the assertion. In the second alternative Cauchy's
inequality gives, uniformly for $b'\in G_Q$ and
$1\le J_0\le (D')^2 Q^\nu$,
\begin{equation}\label{eq:intervalcusp}
 \left(\frac1{\sqrt{QJ_0}}\sum_{j\le J_0}|\mathcal K(b'j)|\right)^2
 \ll_g Q^{o(1)}\frac{(D')^{1+9/19}(J_0+(D')^2)}Q
 \ll_g Q^{-9\nu+o(1)} .
\end{equation}
Use \eqref{eq:lengths} with $Q,L_0$ in place of $q,N$.
Since $R^3\le Q^{1-\delta}$ for large $Q$, the direct sum still
gives $1+o(1)$. The interval in \eqref{eq:intervalcusp} suffices
since
\[
  YQ^{\delta/4}\ll_g (D')^2 Q^{3\nu/8}\le (D')^2Q^\nu .
\]
Use \eqref{eq:dual-interval} with $a=0$ and $C=Q^{-9\nu/2}$,
using the cusp weights from the proof of Lemma~\ref{lem:cusp}.
The dual sum is $O_g(Q^{-9\nu/2+\delta/32+o(1)})$, proving
the first assertion.

For the ranks use this assertion in place of
Theorem~\ref{th:conductor} in the proof of
Theorem~\ref{th:several}.
\end{proof}

\end{document}